\documentclass[a4paper,UKenglish,cleveref, autoref, thm-restate,nolineno]{socg-lipics-v2021}
\hideLIPIcs

\newtheorem{prob}[theorem]{Problem}
\usepackage{todonotes}

\usepackage{tikz}
\title{The Erd\H{o}s--Szekeres Theorem for Not Too Restricted Point Sets} 

\author{Todor Anti\'{c}}{Department of Applied Mathematics, Faculty of Mathematics and Physics, Charles University, Czechia}{todor@kam.mff.cuni.cz}{https://orcid.org/0009-0008-6521-7987}{}

\author{Martin Balko}{Department of Applied Mathematics, Faculty of Mathematics and Physics, Charles University, Czechia}{balko@kam.mff.cuni.cz}{https://orcid.org/0000-0001-9688-9489}{}

\author{Koki Furukawa}{Department of Applied Mathematics, Faculty of Mathematics and Physics, Charles University, Czechia}{koki@kam.mff.cuni.cz}{https://orcid.org/0009-0003-7035-6336}{}

\author{Jelena Gli\v{s}i\'{c}}{Department of Applied Mathematics, Faculty of Mathematics and Physics, Charles University, Czechia}{glisic@kam.mff.cuni.cz}{https://orcid.org/0009-0002-0792-3070}{}

\author{Pavel Valtr}{Department of Applied Mathematics, Faculty of Mathematics and Physics, Charles University, Czechia}{valtr@kam.mff.cuni.cz}{https://orcid.org/0000-0002-3102-4166}{}

\authorrunning{T. Anti\'{c}, M. Balko, K. Furukawa, J. Gli\v{s}i\'{c}, P. Valtr} 

\Copyright{Todor Anti\'{c}, Martin Balko, Koki Furukawa, Jelena Gli\v{s}i\'{c}, Pavel Valtr} 



\category{} 

\relatedversion{} 

\funding{All authors were supported by grant no.\ 23-04949X of the Czech Science Foundation (GAČR). T.A., K.F., J.G. and P.V. were supported by the Charles University Grant Agency (GA UK) project number 378426.}

\DeclareMathOperator{\diam}{diam}

\DeclareMathOperator{\vol}{Vol}

\newif\ifinappendix
\inappendixfalse

\newcommand{\IfAppendix}[2]{%
  \ifinappendix #1\else #2\fi
}

\newcommand{\restateref}[1]{%
  \IfAppendix
    {\hyperref[#1]{$\star$}}
    {\hyperref[#1*]{$\star$}}%
}
\EventEditors{John Q. Open and Joan R. Access}
\EventNoEds{2}
\EventLongTitle{42nd Conference on Very Important Topics (CVIT 2016)}
\EventShortTitle{CVIT 2016}
\EventAcronym{CVIT}
\EventYear{2016}
\EventDate{December 24--27, 2016}
\EventLocation{Little Whinging, United Kingdom}
\EventLogo{}
\SeriesVolume{42}
\ArticleNo{23}

\begin{document}

\maketitle
\begin{abstract}
For an integer $d \geq 2$ and a finite set $P$ of points from $\mathbb{R}^d$, let $\Delta(P)$ be the ratio of the maximum pairwise distance to the minimum pairwise distance of points from $P$. 
We address questions posed by Dumitrescu and T\'{o}th (2022) and prove that, for every  $\gamma \in [\frac{1}{d},1)$, there is an $\varepsilon = \varepsilon(d,\gamma)>0$ such that any set $P$ of $n$ points in $\mathbb{R}^{d}$ with $\Delta(P) \in O(n^\gamma)$ contains $\Omega(n^{\varepsilon})$ points in convex position. 
This generalizes the results of Valtr (1992), Dumitrescu and T\'{o}th (2022), and Bukh and Dong (2025). 
We also prove that, for $k\in\mathbb{N}$ and set $P$ of $n$ points in $\mathbb{R}^3$ with $\Delta(P)\in O(n^{\frac{1}{3}})$, it is NP-hard to decide whether $P$ contains $k$ points in convex position, solving a problem by Dumitrescu and T\'{o}th (2022).
Finally, we provide a polynomial-time approximation algorithm for the problem of finding the largest subset in convex position in point sets $P \subset \mathbb{R}^d$ with $\Delta(P) \in O(n^\gamma)$ and $\gamma \in [\frac{1}{d},1)$. 
\end{abstract}

\section{Introduction}

For an integer $d \geq 2$, a finite set $P$ of points from $\mathbb{R}^d$ is in \emph{general position} if every subset of $P$ of size at most $d+1$ is affinely independent.
We say that a point set is in \emph{convex position} if none of its points lies in the convex hull of the remaining points.
In 1935, Erd\H{o}s and Szekeres~\cite{ESoriginal} proved that for every integer $k\geq 2$, there is a positive integer $n$ such that every set of $n$ points in general position in the plane contains a subset of $k$ points in convex position. 
This result is commonly referred to as the \emph{Erd\H{o}s--Szekeres theorem} and is considered one of the cornerstones of discrete geometry and Ramsey theory. 
The minimum such number $n$ is denoted by $\mathrm{ES}(k)$. 
In their original paper, Erd\H{o}s and Szekeres~\cite{ESoriginal} proved that $\mathrm{ES}(k) \leq \binom{2k-4}{k-2}+1$ and conjectured that $\mathrm{ES}(k) = 2^{k-2}+1$. 
In the 1960s, they supported their conjecture by providing the lower bound $\mathrm{ES}(k)\ge2^{k-2}+1$~\cite{ESlower}. 
However, despite more than 90 years of extensive work by many authors (see, for example,~\cite{balkoBaek26,Chung1998,ESupper,Mojarrad2016,ESupperSuk,Toth1998}), this conjecture still remains open. 
In 2017, Suk~\cite{ESupperSuk} nearly settled the conjecture asymptotically by proving that $\mathrm{ES}(k) = 2^{(1+o(1))k}$.
Currently, the best-known upper bound is due to Holmsen et al.~\cite{ESupper}, who refined the lower-order term in the exponent.

This problem was also studied in higher dimensions. 
For an integer $d \geq 2$, let $\mathrm{ES}_d(k)$ be the minimum positive integer $n$ such that every set of $n$ points in $\mathbb{R}^d$ in general position contains $k$ points in convex position. 
Note that $\mathrm{ES}_2(k) = \mathrm{ES}(k)$. Using a projection-based argument, Valtr~\cite{ValtrThesisCU} observed that $\mathrm{ES}_2(k)\ge \mathrm{ES}_3(k) \ge \mathrm{ES}_4(k)\ge \cdots$, indicating that higher dimensions yield larger subsets in convex position.
This indeed turned out to be the case, as Pohoata and Zakharov~\cite{Pohoata2025} recently proved that $\mathrm{ES}_d(k) = 2^{o(k)}$ for every $d \geq 3$.
On the other hand, K\'arolyi and Valtr~\cite{karolyi2003point} showed that $\mathrm{ES}_d(k) \ge 2^{c_d k^\frac{1}{d-1}}$ for $d\ge 3$, where $c_d > 0$ is a constant depending only on $d$.
Thus, even in higher dimensions, there are point sets $P$ where the size of the largest subset of $P$ in convex position is only polylogarithmic in $|P|$.

In contrast, a classical result of Jarn\'ik \cite{jarnik1926} shows that the $\sqrt{n} \times \sqrt{n}$ grid contains subsets of $\Omega(n^{1/3})$ points in convex position.
In fact, polynomial-sized subsets in convex position can be found in a more general class of \emph{dense} point sets.
For a point set $P$ of size at least two in $\mathbb{R}^d$, the \emph{spread} $\Delta(P)$ of $P$ is the ratio between the maximum and minimum distance between the points of $P$. 
Formally, $\Delta(P) = \frac{\max_{p,q\in P, p \neq q}d(p,q)}{\min_{p,q\in P, p \neq q}d(p,q)}$, where $d(p,q)$ denotes the Euclidean distance between $p$ and $q$. We set $\Delta(P)=1$ when $|P|\leq1$. 
If $\Delta(P) \le \alpha n^{\frac{1}{d}}$, for some fixed $\alpha>0$, then $P$ is called \emph{dense}.
It follows from a simple packing argument (see~\cite[Page~2]{Bukh2025} or~\cite[Proposition~4.10]{Valtr1992}) that every set $P$ of $n$ points in $\mathbb{R}^d$ satisfies 
\begin{equation}
\label{eq-minSpread}
\Delta(P) \geq \frac{1}{3} \cdot n^{\frac{1}{d}}.
\end{equation} 
Hence, dense point sets have the smallest possible exponent in their spread.

By a result of Alon, Katchalski, and Pulleyblank~\cite{Alon1989}, every dense set of $n$ points in the plane in general position contains $\Omega(n^{1/4})$ points in convex position.
Thus, density is enough to guarantee polynomial-sized subsets in convex position.
Valtr~\cite{Valtr1992} later improved the bound to $\Omega(n^{1/3})$ and provided an asymptotically matching upper bound. 

Recently, these problems were considered in higher dimensions. Dumitrescu and T\'{o}th~\cite{DumiToth2022} proved the case $d=3$, and, independently, Bukh and Dong~\cite{Bukh2025} proved the following result.

\begin{restatable}[\cite{Bukh2025}]{theorem}{bukhdongthm}
\label{thm:bukhdong}
For every integer $d \geq 2$ and every real number $\alpha > 0$, there exists $\beta = \beta (d,\alpha) > 0$ such that each set $P$ of $n$ points in $\mathbb{R}^d$ in general position with $\Delta(P) \leq \alpha n^{\frac{1}{d}}$ contains $\beta n^{\frac{d-1}{d+1}}$ points in convex position.
\end{restatable}

This extends the result of Valtr~\cite{Valtr1992} about dense planar point sets and shows that density guarantees polynomial-sized subsets in convex position even in higher dimensions.
Moreover, Bukh and Dong~\cite{Bukh2025} also provided an asymptotically matching upper bound.

\begin{restatable}[\cite{Bukh2025}]{theorem}{bukhdongtheoremtwo}\label{thm:bukhdongtwo}
For every integer $d\ge 2$, there is a constant $\beta = \beta(d)>0$ such that for any positive
integer $n$ there exists a set $P$ of $n$ points in $\mathbb{R}^d$ in general position with $\Delta(P)\le 2n^{\frac{1}{d}}$ containing no subset of $\beta n^{\frac{d-1}{d+1}}$ points in convex position.
\end{restatable}

It is natural to ask whether one can still obtain polynomial-sized subsets in convex position when the density constraints are relaxed.
For fixed $\alpha>0$ and $\gamma>0$, let $P$ be a set of $n$ points in $\mathbb{R}^d$ in general position with $\Delta(P) \leq \alpha n^\gamma$.
By~\eqref{eq-minSpread}, such sets exist for arbitrarily large $n$ with fixed $\alpha$ only if $\gamma \geq \frac{1}{d}$.
If $\gamma \geq 1$, there exist such point sets $P$ whose largest subset in convex position has size only polylogarithmic in $n$~\cite{karolyi2003point}.
However, the question has not been fully resolved for $\gamma \in (\frac{1}{d},1)$.

There has been some progress in this direction, but there are no asymptotically tight estimates for $\gamma\in(1/d,1)$.
Valtr~\cite{Valtr1992} showed that, for every $\gamma \in [\frac{1}{2}, \frac{3}{4})$ and for every $\alpha > 0$, there exists a positive constant $\beta = \beta(\alpha, \gamma)$ such that every set $P$ of $n$ points in the plane in general position with $\Delta(P) \leq \alpha n^{\gamma}$ contains at least $\beta n^{1 - \frac{4}{3}\gamma}$ points in convex position.
This gives a polynomial lower bound in the case $d=2$ and $\gamma \in [\frac{1}{2}, \frac{3}{4})$.
For the remaining planar range $\gamma\in[\frac{3}{4},1)$, Valtr~\cite{Valtr1994} announced a polynomial lower bound without proof in his dissertation; see also~\cite{DumiToth2022}.
For $d=2$ and $\gamma \in [\frac{1}{2},1)$, Valtr~\cite{Valtr1992} provided an upper bound by constructing sets $P$ of $n$ points in the plane in general position with $\Delta(P) = O(n^\gamma)$ and no $c n^{2(1-\gamma)/3}$ points in convex position for some constant $c>0$.
Finally, Dumitrescu and T\'{o}th~\cite{DumiToth2022} provided polynomial lower bounds for $d=3$ and $\gamma \in [\frac{1}{3},\frac{2}{3})$ by showing that, for every $\alpha > 0$ and $\gamma \in [\frac{1}{3}, \frac{2}{3})$, there is $\beta = \beta(\alpha, \gamma) > 0$ such that every set $P$ of $n$ points in~$\mathbb{R}^3$ in general position with $\Delta(P) \le \alpha n^{\gamma}$ contains at least $\beta n^{1 - \frac{3}{2}\gamma}$ points in convex position.

Since the known bounds do not match and polynomial lower bounds were available only for some values of $\gamma$, Dumitrescu and T\'{o}th~\cite{DumiToth2022} posed the following two problems.

\begin{prob}[\cite{DumiToth2022}]
\label{prob1}
Let $d = 2$. 
What upper bounds on the size of the largest subset in convex position can be derived when $\gamma \in (\frac{1}{2},1)$?
What lower bounds can be derived when $\gamma \in [\frac{3}{4},1)$?
\end{prob}

\begin{prob}[\cite{DumiToth2022}]
\label{prob2}
Let $d = 3$. 
What upper bounds on the size of the largest subset in convex position can be derived when $\gamma \in (\frac{1}{3},1)$?
What lower bounds can be derived when $\gamma \in [\frac{2}{3},1)$?
\end{prob}

Combinatorial results related to the Erd\H{o}s--Szekeres theorem inspired research on related computational problems. 
Already in 1980, Chv\'atal and Klincsek~\cite{chvatal} proved that the largest subset in convex position of a set $P$ of $n$ points in $\mathbb{R}^2$ can be found in $O(n^3)$ time. Another related problem is finding the largest subset of $P$ in convex position that contains no other point of $P$ in the interior. Using the approach of Chv\'atal and Klincsek, Avis
and Rappaport \cite{avis} showed that such a set can be found in $O(n^3)$ time as well. 
Subsequently, Dobkin, Edelsbrunner, and Overmars \cite{dobkin} improved this to $O(k_3(P))$, where $k_3(P)$ is the number of empty triangles in $P$ (note that $k_3(P)\le n^3$).
These results do not generalize to $\mathbb{R}^d$ for $d\ge 3$. In particular, Giannopoulos, Knauer and Werner \cite{giannopoulos} proved that finding the largest subset in convex position is NP-hard already in $\mathbb{R}^{3}$. 

When it comes to dense sets, less is known. The only algorithmic result we are aware of for dense sets is due to Dumitrescu and T\'oth~\cite{DumiToth2022}, who showed that an $\Omega(n^{-\frac{d-1}{d(d+1)}})$-factor approximation of the size of the largest subset in convex position of a dense set of $n$ points in~$\mathbb{R}^d$ for $d\ge 3$ can be computed in $O_d(n\log n)$ expected time. 
However, they were not aware of a proof that this problem is NP-hard, and posed the following problem. 

\begin{prob}[\cite{DumiToth2022}]\label{prob:complexity}
    Is the decision problem of finding a maximum-cardinality subset in convex position in a given finite set in $\mathbb{R}^3$ still NP-complete for density-restricted sets?
\end{prob}

\section{Our Results}

In this paper, we address Problems~\ref{prob1} and~\ref{prob2} and provide general polynomial lower bounds on the size of the largest subset of points in convex position for all feasible values of $d$ and $\gamma$.
In particular, we obtain the following result.

\begin{restatable}{theorem}{maintheorem}\label{thm:main}
For every integer $d \geq 2$ and all real numbers $\alpha > 0$ and $\gamma \in [\frac{1}{d},1)$, there exist $\beta = \beta (d,\alpha, \gamma) > 0$ and $\varepsilon = \varepsilon(d,\gamma) > 0$ such that each set $P$ of $n$ points in $\mathbb{R}^d$  with $\Delta(P) \leq \alpha n^{\gamma}$ contains $\beta n^{\varepsilon}$ points in convex position.
\end{restatable}

Although our lower bounds in Theorem~\ref{thm:main} are polynomial for any fixed $d$, $\alpha$, and $\gamma$, their exponent $\varepsilon$ decreases relatively fast as $\gamma$ approaches 1.
For example, in the case $d=2$, it can be shown that 
$
\varepsilon(2,\gamma) = 2^{-(\frac{1}{2} + o(1)) (\log_2 \frac{1}{1-\gamma})^2}
$
as $\gamma$ approaches 1 from below.

However, we can provide much stronger and more explicit estimates under the assumption that our point set does not contain large subsets with a spread significantly smaller than $n^\gamma$. 
This idea is formally captured by the following new definition of regularity. 

\begin{definition}
Let $d\geq2$ be an integer, let $\frac{1}{d}\leq\Gamma\leq\gamma<1$,
and let $P$ be a set of $n$ points in $\mathbb{R}^d$.
We say that $P$ is \emph{$\Gamma$-regular}
(with respect to $\gamma$) if every subset $Q\subseteq P$
with $|Q|\geq m(n,\gamma,\Gamma)
:=n^{\frac{\gamma(1-\Gamma)}{(d-1)(1+\Gamma)}}$
satisfies $\Delta(Q)\geq |Q|^\Gamma/3$.
\end{definition}

Note that, by~\eqref{eq-minSpread}, every set of $n$ points in $\mathbb{R}^d$ is $\frac{1}{d}$-regular for every positive integer $n$.
For point sets satisfying $\Delta(P)\leq\alpha n^\gamma$ with fixed $\alpha>0$, the restriction $\Gamma\leq\gamma$ is necessary for arbitrarily large $n$, as taking $Q=P$ gives $n^\Gamma/3\leq\Delta(P)\leq\alpha n^\gamma$.

Using the definition of $\Gamma$-regular point sets, we can provide the following explicit lower bound that is the core of the proof of Theorem~\ref{thm:main}.

\begin{restatable}{theorem}{regulartheorem}\label{thm:regular}
For every integer $d \geq 2$ and all real numbers $\alpha > 0$, $\gamma \in [\frac{1}{d},1)$, and $\Gamma \in [\frac{1}{d},\gamma]$, there exists $\beta = \beta (d,\alpha, \Gamma) > 0$ such that, for every sufficiently large $n$, each $\Gamma$-regular set $P$ of $n$ points in $\mathbb{R}^d$  with $\Delta(P) \leq \alpha n^{\gamma}$ contains $\beta n^{1-\frac{2\gamma}{1+\Gamma}}$ points in convex position.
\end{restatable}

In particular, if $\Gamma=\gamma$, then Theorem~\ref{thm:regular} gives $\beta n^{(1-\gamma)/(1+\gamma)}$ points in convex position for $\gamma$-regular sets of $n$ points in $\mathbb{R}^d$ with spread at most $\alpha n^\gamma$ 
for every $\gamma \in [\frac{1}{d},1)$ and every sufficiently large $n$.
Additionally, since every set of $n$ points in~$\mathbb{R}^d$ is $\frac{1}{d}$-regular, choosing $\Gamma=1/d$ in Theorem~\ref{thm:regular} immediately yields the lower bound $\beta n^{1-\frac{2d\gamma}{d+1}}$ for every sufficiently large $n$ and every set of $n$ points in $\mathbb{R}^d$  with spread at most $\alpha n^\gamma$.
This estimate coincides with the bound $\beta n^{1 - \frac{4}{3}\gamma}$ by Valtr~\cite{Valtr1992} for $d=2$ and with the bound $\beta n^{1 - \frac{3}{2}\gamma}$ by Dumitrescu and T\'{o}th~\cite{DumiToth2022} for $d=3$.
Finally, by setting $\gamma=\Gamma=1/d$, the statement of Theorem~\ref{thm:regular} becomes Theorem~\ref{thm:bukhdong}, for which there is an asymptotically matching upper bound (Theorem~\ref{thm:bukhdongtwo}). 

Next, we give a significantly simpler proof of an asymptotic version of Theorem~\ref{thm:bukhdongtwo} by Bukh and Dong~\cite{Bukh2025}.
While their proof generalizes the construction of Valtr~\cite{Valtr1992} of planar point sets with no 7-holes to higher dimensions, we instead show a much simpler one-page proof.
Our approach is based on a result by B\'{a}r\'{a}ny~\cite{barany01} about the probability that randomly drawn points from a convex body are in convex position, and it requires only standard probabilistic arguments.
The resulting statement also shows that with positive probability it suffices to choose a subset of a random sample of points from a unit ball, although the spread constant $2$ in Theorem~\ref{thm:bukhdongtwo} is replaced by a constant depending on $d$.

\begin{restatable}[\restateref{thm:upperBoundDense}]{theorem}{upperBoundDense}
\label{thm:upperBoundDense}
For every integer $d\ge 2$, there are constants $\alpha=\alpha(d)>0$ and $\beta = \beta(d)>0$ such that for any positive
integer $n$, a random sample of $2n$ points from a $d$-dimensional ball of unit volume contains with positive probability a set $P$ of $n$ points in general position with $\Delta(P) \leq \alpha n^{\frac{1}{d}}$ containing no subset of $\beta n^{\frac{d-1}{d+1}}$ points in convex position.
\end{restatable}

We also address the first part of Problems~\ref{prob1} and~\ref{prob2} by providing an upper bound for any $d$ and $\gamma$.
Although this bound is not tight even in the case $\gamma=1/d$, it decreases the exponent with $\gamma$ approaching 1. For $d=2$, the bound $O(n^{2(1-\gamma)/3})$ of Valtr~\cite{Valtr1992} is stronger.

\begin{restatable}[\restateref{thm:upperBound}]{theorem}{upperBound}
\label{thm:upperBound}
For every integer $d \geq 2$ and a real number $\gamma \in [\frac{1}{d},1)$, there are constants $n_0=n_0(d,\gamma)$, $\alpha = \alpha(d)$, and $\beta = \beta(d,\gamma)$ such that for every $n \geq n_0$ there is a set $P^d_\gamma(n)$ of $n$ points in general position in $\mathbb{R}^d$ satisfying $\Delta(P^d_\gamma(n)) \leq \alpha n^\gamma$ such that no subset of $P^d_\gamma(n)$ in convex position has size larger than $\beta n^{1-\gamma}$.
\end{restatable}

Lastly, we consider some computational problems related to our results. 
First, we solve Problem \ref{prob:complexity}, by proving the following result. 

\begin{restatable}[\restateref{thm:hardness}]{theorem}{hardness}
\label{thm:hardness}
     Let $\alpha\ge100$ be a constant. For a positive integer $k$ and a set $P$ of $n$ points in general position in $\mathbb{R}^3$ with $\Delta(P)\le
     \alpha n^{\frac{1}{3}}$, it is NP-hard to decide whether $P$ contains a subset of $k$ points in convex position. 
\end{restatable}

Recall that, without the density restriction, the problem was already known to be NP-complete \cite{giannopoulos} for $d \geq 3$ and polynomial-time solvable for $d=2$~\cite{chvatal}.

The proofs of Theorems \ref{thm:main} and \ref{thm:regular} provide us with a randomized algorithm for finding large sets in convex position within density-restricted point sets in $\mathbb{R}^d$, for any $d\ge 2$. As our last result, we analyze this algorithm, and prove the following algorithmic result.

\begin{theorem} \label{thm:approximation}
    For every integer $d\ge 3$ and all real numbers $\alpha>0$ and $\gamma\in [\frac{1}{d},1)$, given a set $P\subset \mathbb R^d$ satisfying $|P|=n$ and $\Delta(P) \le \alpha n^\gamma$, an $\Omega(n^{ \varepsilon(d,\gamma) - \min\{1,\gamma(d-1)\}})$-approximation of the maximum size subset of $P$ in convex position can be computed in $O_{d,\alpha,\gamma}(n^2\log n)$ expected time, where $\varepsilon(d,\gamma)$ is the value from Theorem \ref{thm:main}. 
\end{theorem}

If $\gamma = \frac{1}{d}$, Theorem \ref{thm:approximation} actually becomes exactly \cite[Theorem 27]{DumiToth2022}. Note that our stated running time is $O_{d,\alpha,\gamma}(n^2\log n)$ (as opposed to $O(n \log n)$ stated in \cite{DumiToth2022}), but this discrepancy disappears when $\gamma=\frac{1}{d}$. For sets without density restriction, the best algorithm we are aware of comes from the projection argument of Valtr \cite{ValtrThesisCU} coupled with the planar algorithm of Chv\'atal and Klinscek \cite{chvatal}, and achieves an approximation ratio of only $\Omega(\frac{\log n}{n})$.

The proofs of Theorems~\ref{thm:upperBoundDense},
\ref{thm:upperBound}, and~\ref{thm:hardness} are deferred to Appendices~\ref{sec-appendixC}, \ref{sec-appendixD}, and~\ref{sec-appendixE}, respectively. 

\paragraph*{Open Problems}

While our lower and upper bounds are both polynomial in $n$ for any $d \geq 2$ and $\gamma \in [\frac{1}{d},1)$, the best available exponents do not match for $\gamma>1/d$, so it is natural to try to close the gap.

\begin{prob}
For every integer $d\geq 2$ and $\gamma\in(\frac{1}{d},1)$, determine the asymptotically correct size of the largest subset in convex position that must be contained in every set of $n$ points in $\mathbb{R}^d$ with spread in $O(n^\gamma)$. 
In particular, close the gap between the lower bounds in Theorem~\ref{thm:main} and the upper bounds in Theorems~\ref{thm:upperBoundDense} and~\ref{thm:upperBound}.
\end{prob}

For $\gamma>1/d$, the gap remains even under our regularity assumption.
For $\gamma$-regular sets of $n$ points with spread in $O(n^\gamma)$, where $\gamma\in(\frac{1}{d},1)$, Theorem~\ref{thm:regular} guarantees a subset of $\Omega(n^{(1-\gamma)/(1+\gamma)})$ points in convex position, while no corresponding upper-bound construction is currently known.

\begin{prob}
For every integer $d\geq 2$ and every $\gamma\in(\frac{1}{d},1)$, construct $\gamma$-regular sets of $n$ points in $\mathbb{R}^d$ with spread in $O(n^\gamma)$ containing no large subset in convex position. In particular, determine whether the lower bound $\Omega(n^{(1-\gamma)/(1+\gamma)})$ from Theorem~\ref{thm:regular} is asymptotically tight.
\end{prob}

Numerous variants of classical results in discrete and computational geometry are known for dense point sets; see, for example,~\cite{Antic2026,DumiPachGD,DumitrescuPach,Edelsbrunner1997,Kovcs2019,Valtr1994,Valtr1996}. 
By contrast, much less is known about these variants for the broader class of point sets with spread $O(n^\gamma)$ where $\gamma\in(\frac{1}{d},1)$.
It would therefore be interesting to extend such results to these less restricted point sets, as controlling the spread may still force substantially stronger geometric properties than those guaranteed for arbitrary point sets, just as our results demonstrate for the Erd\H{o}s--Szekeres property.
In particular, one could investigate the number of halving lines, incidence bounds, and the existence of other distinguished geometric configurations, and determine how the corresponding estimates depend on $\gamma$.

\paragraph*{Notation}
We use $S^{d-1}$ to denote the unit sphere $\{x \in \mathbb{R}^d \colon \|x\|_2=1\}$ in $\mathbb{R}^d$. 
For $r>0$ and $x \in \mathbb{R}^d$, we use $B^d(x,r)$ to denote the closed $d$-dimensional ball $\{y \in \mathbb{R}^d \colon \|x-y\|_2 \leq r\}$ of radius $r$ centered at $x \in \mathbb{R}^d$.
We write $B^d(r) = B^d(O,r)$ for the ball centered at the origin $O$. 
We use $\vol_d(X)$ to denote the $d$-dimensional volume of $X \subset \mathbb{R}^d$.
We mostly omit the dimension $d$ when it is clear from the context. 
We let
$SO(d)=\{R\in\mathbb{R}^{d\times d}:R^\top R=I,\ \det R=1\}$ be the group of orientation-preserving orthogonal transformations.
Throughout the paper, $O_a(\cdot)$ denotes big-$O$-notation with an implicit constant that may depend on a parameter $a$. 
We use the same convention for $\Omega_a(\cdot)$ and $\Theta_a(\cdot)$. 
For a positive integer $n$, we use $[n] = \{1,\dots,n\}$.

\section{Proof of Theorem~\ref{thm:regular}}

Here, we prove Theorem~\ref{thm:regular} by showing that for each integer $d \geq 2$ and $\alpha > 0$, $\gamma \in [\frac{1}{d},1)$, and $\Gamma \in [\frac{1}{d},\gamma]$, there exists $\beta = \beta (d,\alpha, \Gamma) > 0$ such that, for every sufficiently large $n$, each $\Gamma$-regular set $P$ of $n$ points in $\mathbb{R}^d$ 
with $\Delta(P) \leq \alpha n^{\gamma}$ has $\beta n^{1-\frac{2\gamma}{1+\Gamma}}$ points in convex position.

\subparagraph{Proof overview}
After normalizing the minimum distance to $1$, we can surround $P$ by a ball of radius $r \in O(n^\gamma)$ and place many disjoint, very thin hypercylinders near the boundary of a ball, arranged into a family $\mathcal{H}$ so that choosing one point from each hypercylinder automatically produces a set in convex position. 
The key probabilistic step is to show that a randomly positioned and oriented hypercylinder contains exactly one point of $P$ with sufficiently large probability.
Its chance of containing a fixed point is proportional to its volume, while the chance of also containing another point is small because the cylinder is thin and a random orientation is unlikely to place two separated points within its short axial range. 
The $\Gamma$-regularity assumption controls how many points can lie near any given point, ensuring that these pairwise ``collision'' probabilities do not overwhelm the singleton probability. 
The hypercylinder proportions are then chosen to balance this probability against the number of disjoint hypercylinders that can be packed around the sphere. 
Finally, randomly rotating and translating the entire hypercylinder family $\mathcal{H}$ and averaging shows that some placement of $\mathcal{H}$ contains points of $P$ in at least $\Omega\left(n^{1-\frac{2\gamma}{1+\Gamma}}\right)$ different hypercylinders; selecting one point from each yields the required subset in convex position.

A $d$-dimensional \emph{hypercylinder} $H_{s,t}$ is the set $B^{d-1}(s) \times [0,t]$ for some real numbers $s,t>0$.
For $r>0$ and an isometry $g \colon \mathbb{R}^d \to \mathbb{R}^d$, a congruent copy $g(H_{s,t})$ of the hypercylinder $H_{s,t}$ \textit{is attached to $B^d (r)$ from inside} if
$g(H_{s,t}) \subset B^d (r)$ and the boundary of its $(d-1)$-dimensional base $g((\partial B^{d-1}(s))\times\{t\})$ lies on $\partial B^d (r)$.
The \emph{axis} of $g(H_{s,t})$ is the oriented line passing from the center of its base $g(B^{d-1}(s)\times\{0\})$ to the center of the base $g(B^{d-1}(s)\times\{t\})$.

\begin{restatable}[\restateref{lem:place R}]{lemma}{placeR}
\label{lem:place R}Let $d \ge 2$ be an integer and $r, s, t$ be positive real numbers with $s > t > 0$.
Assume that $s \le \varepsilon_0 r$ for a sufficiently small constant $\varepsilon_0 = \varepsilon_0(d) > 0$.
Then, there exists a family of $N$ pairwise disjoint congruent copies of $H_{s,t}$ attached to $B^d(r)$ from the inside such that $N \in \Omega_d((r/h)^{(d-1)/2})$ where $h = t + r - \sqrt{r^2 - s^2}$, and every set obtained by choosing at most one point from each hypercylinder is in convex position.
\end{restatable}

The proof can be found in Appendix~\ref{sec-appendixB}.
Let $P$ be a set of $n$ points in $\mathbb{R}^d$  satisfying $\Delta (P) \leq \alpha n^{\gamma}$ for some $\alpha>0$ and $\gamma \in [\frac{1}{d},1)$. 
We normalize $P$ so that the minimum distance between distinct points of $P$ is~1. 
Then, we may assume that $\min_{p,q\in P, p \neq q} d(p,q)=1$ and $P \subset B^d (r)$, where $r = \alpha n^{\gamma}$.

\begin{restatable}[\restateref{lem:annulus}]{lemma}{annulus}
\label{lem:annulus}
Let $P$ be a set of points in $\mathbb{R}^d$  with $\min_{p,q\in P, p \neq q} d(p,q)=1$. 
For each point $p \in P$ and for every non-negative integer $j$, the set $N_j^d (p) = \{ q \in P : j < d(p,q) \leq j+1 \}$ satisfies $|N_j^d (p)| \in O_d ((j+1)^{d-1})$.
\end{restatable}

The proof can be found in Appendix~\ref{sec-appendixB}.
For a point $z \in \mathbb{R}^d$, real numbers $s,t > 0$, and a direction $\varphi \in S^{d-1}$,
we define the $d$-dimensional hypercylinder $H_{s,t}(z,\varphi)$ as the congruent copy of $H_{s,t}=B^{d-1}(s) \times [0,t]$ whose centroid is $z$ and whose axis points in the direction $\varphi$. 

\begin{lemma} 
\label{lem:probability}
Let $P$ be a set of $n$ points in $\mathbb{R}^d$ 
with $\min_{p,q\in P, p \neq q} d(p,q)=1$ and 
$P \subset B^d (r)$, where $r = \alpha n^{\gamma}$ for some $\alpha>0$ and $\gamma \in [\frac{1}{d},1)$. 
For $s \in [1, r]$ and $t\in (0,s]$, let $z \in B^d(3r)$ and $\varphi \in S^{d-1}$ be chosen independently and uniformly at random. 
Then, there are constants $c_1=c_1(d,\alpha)>0$ and $C_1=C_1(d,\alpha)>0$ such that, for every $p \in P$,
\[
\Pr\left[H_{s,t}(z,\varphi) \cap P = \{p\}\right]
\geq c_1\frac{t\cdot s^{d-1}}{n^{\gamma d}}
-C_1\frac{t^2\cdot s^{d-1}}{n^{\gamma d}}
\left(|N_0^d(p)|+\sum_{j=1}^{\lfloor 3s \rfloor} \frac{|N_j^d(p)|}{j}\right).
\]
\end{lemma}
\begin{proof}
Fix an arbitrary point $p \in P$.
Note that since $z$ is chosen uniformly at random inside $B^d(3r)$ and since the entire region $p - H_{s,t}(0, \varphi)$ of all valid locations of $z$ is fully contained within $B^d(3r)$ for any orientation $\varphi$, as $t \leq s \leq r$, the probability that the fixed point $p$ falls inside $H_{s,t}(z, \varphi)$ is the ratio of the volume of $H_{s,t}(z, \varphi)$ to the volume of the region $B^d(3r)$ from which $z$ is drawn.
That is, 
\begin{equation}
\label{eq-probability1}
\Pr\left[p \in H_{s,t}(z,\varphi)\right] = \frac{\vol(H_{s,t}(z,\varphi))}{\vol(B^d(3r))} \in \Theta_{d,\alpha}\left(\frac{t\cdot s^{d-1}}{n^{\gamma d}}\right),
\end{equation}
where we used $\vol(B^d(3r)) \in \Theta_d((3r)^d)$ together with $r^d = (\alpha n^{\gamma})^d = \alpha^d n^{\gamma d} \in \Theta_{d,\alpha}(n^{\gamma d})$, and
$
\vol(H_{s,t}(z, \varphi)) = \vol(B^{d-1}(s)) \cdot t \in \Theta_d\left(t\cdot s^{d-1}\right)$.

We now bound the probability that $H_{s,t}(z,\varphi)$ contains $p$ and a different point $q \in P$. 

\begin{claim}
\label{claim:twopts}
The probability that $H_{s,t}(z,\varphi)$ contains two distinct fixed points $p,q$ from $P$ is at most $O_{d,\alpha} \left(\frac{t\cdot s^{d-1}}{ n^{\gamma d}}\cdot\frac{t}{d(p,q)} \right)$.
\end{claim}
\begin{claimproof}[Proof of Claim~\ref{claim:twopts}]
    Set $x = d(p,q)$. 
    The probability that we consider can be expressed as 
    \[\Pr\left[p,q \in H_{s,t}(z,\varphi)\right]= \Pr\left[p \in  H_{s,t}(z,\varphi)\right] \cdot \Pr\left[q\in H_{s,t}(z,\varphi) \mid p\in H_{s,t}(z,\varphi)\right].
    \]
    The first term can be estimated using the upper bound in~\eqref{eq-probability1}.
    
    To estimate the second term, assume $p \in H_{s,t}(z,\varphi)$. 
    The event $p\in H_{s,t}(z,\varphi)$ does not change the uniform distribution of $\varphi$, since the set of centers $z$ for which $p\in H_{s,t}(z,\varphi)$ has the same volume and is fully contained in $B^d(3r)$.
    If also $q\in H_{s,t}(z,\varphi)$, then the difference between the axial coordinates of $p$ and $q$ is at most $t$, and thus $|\langle q-p,\varphi\rangle|\leq t$.
    By rotational invariance, the probability of this event is the relative volume of a spherical belt of width $O(t/x)$ if $t<x$, and it is trivially at most $1$ if $t\geq x$; see Figure~\ref{Fig:twopoints}.
    Consequently,
    \[
    \Pr\left[q\in H_{s,t}(z,\varphi) \mid p\in H_{s,t}(z,\varphi)\right]
    \leq C_d\min\left\{1,\frac{t}{x}\right\}
    \leq C_d\frac{t}{x}
    \]
    for some constant $C_d>0$.
    Combining this estimate with~\eqref{eq-probability1} proves the claim. 
\end{claimproof}

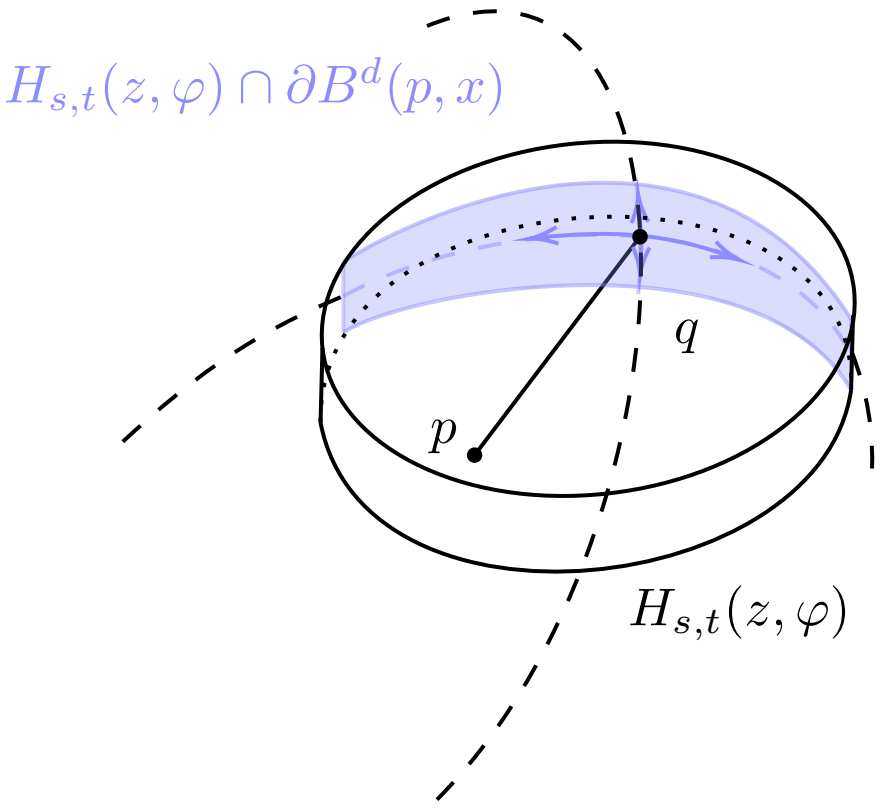
\begin{figure}[htbp]
    \centering
    \tikzset{every picture/.style={line width=0.75pt}}
\begin{tikzpicture}[x=0.75pt,y=0.75pt,yscale=-0.64,xscale=0.64]
\draw (347.2,228.32) -- (412.07,142.7);
\draw [fill={rgb,255:red,0;green,0;blue,0},fill opacity=1] (344.97,228.32) .. controls (344.97,227.07) and (345.97,226.06) .. (347.2,226.06) .. controls (348.44,226.06) and (349.44,227.07) .. (349.44,228.32) .. controls (349.44,229.56) and (348.44,230.57) .. (347.2,230.57) .. controls (345.97,230.57) and (344.97,229.56) .. (344.97,228.32) -- cycle;
\draw [fill={rgb,255:red,0;green,0;blue,0},fill opacity=1] (409.83,142.7) .. controls (409.83,141.46) and (410.83,140.45) .. (412.07,140.45) .. controls (413.3,140.45) and (414.3,141.46) .. (414.3,142.7) .. controls (414.3,143.95) and (413.3,144.95) .. (412.07,144.95) .. controls (410.83,144.95) and (409.83,143.95) .. (409.83,142.7) -- cycle;
\draw [color={rgb,255:red,140;green,140;blue,255},draw opacity=1] (371.16,143.18) .. controls (400.73,139.85) and (423.73,141.4) .. (449.27,151.11);
\draw [shift={(450.83,151.71)},rotate=201.39] [color={rgb,255:red,140;green,140;blue,255},draw opacity=1] [line width=0.75] (10.93,-3.29) .. controls (6.95,-1.4) and (3.31,-0.3) .. (0,0) .. controls (3.31,0.3) and (6.95,1.4) .. (10.93,3.29);
\draw [shift={(368.82,143.45)},rotate=353.16] [color={rgb,255:red,140;green,140;blue,255},draw opacity=1] [line width=0.75] (10.93,-3.29) .. controls (6.95,-1.4) and (3.31,-0.3) .. (0,0) .. controls (3.31,0.3) and (6.95,1.4) .. (10.93,3.29);
\draw [color={rgb,255:red,140;green,140;blue,255},draw opacity=1] (411.47,128.43) .. controls (412.76,147.37) and (412.78,141.58) .. (412.15,155.83);
\draw [shift={(412.07,157.72)},rotate=272.47] [color={rgb,255:red,140;green,140;blue,255},draw opacity=1] [line width=0.75] (10.93,-3.29) .. controls (6.95,-1.4) and (3.31,-0.3) .. (0,0) .. controls (3.31,0.3) and (6.95,1.4) .. (10.93,3.29);
\draw [shift={(411.32,126.18)},rotate=86.21] [color={rgb,255:red,140;green,140;blue,255},draw opacity=1] [line width=0.75] (10.93,-3.29) .. controls (6.95,-1.4) and (3.31,-0.3) .. (0,0) .. controls (3.31,0.3) and (6.95,1.4) .. (10.93,3.29);
\draw [color={rgb,255:red,140;green,140;blue,255},draw opacity=0.5,dash pattern={on 4.5pt off 4.5pt}] (295.76,165.98) .. controls (350.19,135.94) and (462.02,124.68) .. (494.82,188.89);
\draw [color={rgb,255:red,140;green,140;blue,255},draw opacity=0.4,dash pattern={on 4.5pt off 4.5pt}] (410.57,121.67) .. controls (412.07,132.19) and (412.81,150.96) .. (411.32,165.23);
\draw [color={rgb,255:red,140;green,140;blue,255},draw opacity=0.5] (295.76,152.46) .. controls (335.27,127.68) and (439.65,87.88) .. (494.82,174.99);
\draw [color={rgb,255:red,140;green,140;blue,255},draw opacity=0.5] (295.76,180.25) .. controls (318.87,164.48) and (457.54,138.95) .. (494.82,202.78);
\draw [color={rgb,255:red,140;green,140;blue,255},draw opacity=0.4] (295.76,152.46) -- (295.76,180.25);
\draw [color={rgb,255:red,140;green,140;blue,255},draw opacity=0.4] (494.82,174.99) -- (494.82,202.78);
\draw [dash pattern={on 4.5pt off 4.5pt}] (209.28,223.06) .. controls (236.86,197.52) and (260.72,180.25) .. (295.76,165.98);
\draw [dash pattern={on 4.5pt off 4.5pt}] (328.56,60.09) .. controls (443.38,13.53) and (436.67,261.36) .. (330.8,365);
\draw [draw opacity=0,fill={rgb,255:red,140;green,140;blue,255},fill opacity=0.3] (305.45,146.46) -- (312.16,143.45) -- (321.85,138.95) -- (332.29,134.44) -- (339,132.19) -- (347.2,129.56) -- (356.9,126.55) -- (365.1,125.05) -- (372.55,123.55) -- (381.5,122.05) -- (388.21,121.67) -- (394.17,121.67) -- (400.88,121.67) -- (406.1,121.67) -- (415.05,122.42) -- (423.25,123.93) -- (429.21,125.43) -- (435.18,126.93) -- (441.89,129.18) -- (447.11,131.44) -- (447.11,131.44) -- (453.82,135.19) -- (459.03,138.19) -- (463.51,141.2) -- (467.98,144.2) -- (472.45,147.96) -- (476.93,152.46) -- (481.4,156.97) -- (485.13,161.48) -- (488.86,165.98) -- (491.84,170.49) -- (494.82,174.99) -- (494.82,202.78) -- (491.84,197.52) -- (488.11,193.02) -- (478.42,184.76) -- (482.15,187.76) -- (482.15,187.76) -- (473.95,181.75) -- (470.22,179.5) -- (465.74,176.5) -- (461.27,173.49) -- (456.05,171.99) -- (452.32,170.49) -- (447.11,168.99) -- (441.89,167.48) -- (438.16,165.98) -- (432.94,164.86) -- (428.47,164.1) -- (424.74,163.73) -- (420.27,162.98) -- (414.3,162.23) -- (406.85,162.23) -- (401.63,161.48) -- (395.66,161.48) -- (390.44,161.48) -- (385.97,161.48) -- (380.75,162.23) -- (375.53,162.23) -- (370.31,162.98) -- (365.84,162.98) -- (361.37,162.98) -- (355.4,163.73) -- (350.93,164.48) -- (345.71,165.23) -- (339.75,165.98) -- (332.29,167.48) -- (326.33,168.99) -- (318.13,171.24) -- (312.91,172.74) -- (306.2,174.99) -- (300.23,178) -- (295.76,180.25) -- (295.76,152.46) -- (300.23,149.84) -- cycle;
\draw (287.56,186.25) .. controls (283.49,148.42) and (326.85,112.68) .. (384.4,106.4) .. controls (441.94,100.13) and (491.89,125.71) .. (495.96,163.54) .. controls (500.03,201.36) and (456.68,237.11) .. (399.13,243.38) .. controls (341.58,249.65) and (291.63,224.08) .. (287.56,186.25) -- cycle;
\draw (287.56,186.26) -- (286.81,215.55);
\draw (495.57,173.49) -- (494.82,202.78);
\draw (286.81,215.55) .. controls (303.96,304.92) and (482.89,284.64) .. (494.82,202.78);
\draw [dash pattern={on 0.84pt off 2.51pt}] (286.81,215.55) .. controls (285.32,115.66) and (499.29,105.15) .. (494.82,202.78);
\draw [dash pattern={on 4.5pt off 4.5pt}] (495.19,188.14) .. controls (497.8,195.27) and (503.77,211.04) .. (503.02,233.57);
\draw [fill={rgb,255:red,0;green,0;blue,0},fill opacity=1] (409.83,142.7) .. controls (409.83,141.46) and (410.83,140.45) .. (412.07,140.45) .. controls (413.3,140.45) and (414.3,141.46) .. (414.3,142.7) .. controls (414.3,143.95) and (413.3,144.95) .. (412.07,144.95) .. controls (410.83,144.95) and (409.83,143.95) .. (409.83,142.7) -- cycle;
\draw (327.4,212.21) node [anchor=north west,inner sep=0.75pt] {$p$};
\draw (423,173) node [anchor=north west,inner sep=0.75pt] {$q$};
\draw (405.07,277.04) node [anchor=north west,inner sep=0.75pt] {$H_{s,t}(z,\varphi)$};
\draw (160.39,70) node [anchor=north west,inner sep=0.75pt,color={rgb,255:red,140;green,140;blue,255},opacity=1] {$H_{s,t}(z,\varphi)\cap\partial B^d(p,x)$};
\end{tikzpicture}
    \caption{An illustration of the proof of Claim~\ref{claim:twopts}.}
    \label{Fig:twopoints}
\end{figure}

Observe that any two points from $H_{s,t}(z,\varphi)$ are at distance at most $\sqrt{(2s)^2 + t^2} = \sqrt{4s^2 + t^2} \leq 3s$, where we used $t \leq s$.
Now, according to Claim~\ref{claim:twopts}, the probability that $H_{s,t}(z,\varphi)$ contains $p$ and \emph{some} other point of $P$ is at most
\begin{equation}
\label{eq-probability2}
O_{d,\alpha}\left(\frac{t^2\cdot s^{d-1}}{n^{\gamma d}}\left(|N_0^d(p)|+\sum_{j=1}^{\lfloor 3s \rfloor} \frac{|N_j^d(p)|}{j}\right)\right),
\end{equation}
where we used $d(p,q)\geq 1$ for $q\in N_0^d(p)$ and $d(p,q)>j$ for $q\in N_j^d(p)$ with $j\geq 1$.

To finish the proof, it follows from~\eqref{eq-probability2} and from the lower bound in~\eqref{eq-probability1} that
there are constants $c_1=c_1(d,\alpha)>0$ and $C_1=C_1(d,\alpha)>0$ such that
\[
\Pr\left[H_{s,t}(z,\varphi) \cap P = \{p\}\right]
\geq c_1\frac{t\cdot s^{d-1}}{n^{\gamma d}}
-C_1\frac{t^2\cdot s^{d-1}}{n^{\gamma d}}
\left(|N_0^d(p)|+\sum_{j=1}^{\lfloor 3s \rfloor} \frac{|N_j^d(p)|}{j}\right).
\]
 \end{proof}

We are now ready to prove Theorem~\ref{thm:regular}.

\begin{proof}[Proof of Theorem~\ref{thm:regular}]
For an integer $d \geq 2$ and real numbers $\alpha > 0$, $\gamma \in [\frac{1}{d},1)$, and $\Gamma \in [\frac{1}{d},\gamma]$, let $P$ be a $\Gamma$-regular set of $n$ points in $\mathbb{R}^d$  with $\min_{p,q\in P, p \neq q} d(p,q)=1$ and 
$P \subset B^d(r)$, where $r = \alpha n^{\gamma}$.
We show that $P$ contains $\beta n^{1-\frac{2\gamma}{1+\Gamma}}$ points in convex position for some $\beta = \beta (d,\alpha, \Gamma) > 0$.

Let $c=c(d,\alpha,\Gamma)>0$ be a sufficiently large constant to be specified later.
We set 
\[\eta = \gamma \frac{1 - \Gamma}{(d-1)(1 + \Gamma)}, \,\, s = \alpha n^{\frac{(d-1)\eta \Gamma}{1-\Gamma}}=\alpha n^{\frac{\gamma \Gamma}{1+\Gamma}},\,\,t = \frac{1}{c n^{\eta(d-1)}},\, \text{ and } \, m = \lceil n^{\eta} \rceil.
\]
Note that $s \in [1, r]$ and $t\in (0,s]$ for a sufficiently large $n$, since $\Gamma \in [\frac{1}{d},\gamma]$ gives $\frac{\gamma \Gamma}{1+\Gamma} \leq \frac{\gamma^2}{1+1/d} < \gamma$, where the second inequality holds strictly for every $\gamma \in (0, 1)$.
Moreover, we have
\begin{equation}
\label{eq-rst}
s^2 \in O_{d,\alpha,\Gamma}(rt),
\end{equation}
since 
\[rt = \frac{\alpha}{c} \cdot n^{\gamma - (d-1)\eta} = \frac{\alpha}{c} \cdot n^{\gamma\left(1-\frac{1-\Gamma}{1+\Gamma}\right)} = \frac{\alpha}{c} \cdot n^{\left(\frac{2\gamma\Gamma}{1+\Gamma}\right)} \in \Omega_{d,\alpha,\Gamma}(s^2).\]
Recall that, since $P$ is $\Gamma$-regular, every $Q \subseteq P$ with $|Q| \geq n^{\eta}$ satisfies $\Delta(Q) \geq |Q|^\Gamma/3$.

Fix an arbitrary point $p \in P$.
For each non-negative integer $j$, we define
\[D_j = \{q \in P \colon d(p,q) \leq j+1\}.\]
Note that $|D_j| = 1+\sum_{i=0}^j |N_i^d(p)|$.
We show that $|D_j| \leq C_0j^{\frac{1}{\Gamma}}$ for all $j \geq m$, where $C_0=C_0(d,\Gamma)>0$.
Indeed, if 
$|D_j| < m$ for a fixed $j \geq m$, then $|D_j| <j \leq j^{\frac{1}{\Gamma}}$ as $\Gamma \leq 1$.
Otherwise, if $|D_j| \geq m$ for a fixed $j \geq m$, then since $P$ is $\Gamma$-regular and $m \geq  n^\eta$, we get 
$
\Delta (D_j) \geq |D_j|^\Gamma/3.
$
On the other hand, since $D_j \subseteq B^d(p,j+1)$, we have
$
\Delta(D_j) \leq 2(j+1)$.
Hence, 
$
|D_j| \leq \left(3 \cdot 2(j+1)\right)^{\frac{1}{\Gamma}} \leq \left(12j\right)^\frac{1}{\Gamma}
$
for all $j \geq m$. Thus, we can take $C_0=\max\{1,12^{1/\Gamma}\}$.

Now, we estimate the expression
$
|N_0^d(p)|+\sum_{j=1}^{\lfloor 3s \rfloor} \frac{|N_j^d(p)|}{j}.
$
For the range $m \leq j \leq \lfloor 3s \rfloor$, if it is nonempty, we derive, using $N_j^d(p) = D_j \setminus D_{j-1}$ and summation by parts,
\begin{align*}
\sum_{j=m}^{\lfloor 3s\rfloor} \frac{|N_j^d(p)|}{j} 
= \frac{|D_{\lfloor 3s\rfloor}|}{\lfloor 3s\rfloor} - \frac{|D_{m-1}|}{m} + \sum_{j=m}^{\lfloor 3s\rfloor-1} |D_{j}| \Big(\frac{1}{j} - \frac{1}{j+1} \Big)
\leq \frac{|D_{\lfloor 3s\rfloor}|}{\lfloor 3s\rfloor}
+ \sum_{j=m}^{\lfloor 3s\rfloor-1} \frac{|D_{j}|}{j^2},
\end{align*}
where we used $\frac{1}{x}-\frac{1}{x+1} \leq \frac{1}{x^2}$ for every $x>0$.
Since $|D_j| \leq C_0j^{\frac{1}{\Gamma}}$ for all $j \geq m$, we obtain
\[
\sum_{j=m}^{\lfloor 3s \rfloor} \frac{|N_j^d(p)|}{j} 
\leq C_0(3s)^{\frac{1}{\Gamma}-1} + C_0\sum_{j=m}^{\lfloor 3s \rfloor-1} j^{\frac{1}{\Gamma} - 2}
\in O_{d,\alpha,\Gamma}(s^{\frac{1}{\Gamma}-1})
= O_{d,\alpha,\Gamma}(n^{\eta(d-1)}),
\]
where the last equality follows from the choice of $s$ and $\eta$.
If $m>\lfloor 3s\rfloor$, the sum is empty and the same estimate holds trivially.
For the range $0 \leq j \leq m-1$, we use the fact that the minimum distance between two points from $P$ is 1 and thus Lemma~\ref{lem:annulus} gives
\[
|N_0^d(p)|+\sum_{j=1}^{m - 1} \frac{|N_j^d(p)|}{j} \in O_d(m^{d-1}) = O_d(n^{\eta(d-1)}),
\] 
where we used the choice of $m$.
By combining these two estimates, we obtain
\begin{equation}
\label{eq-AbelSum}
|N_0^d(p)|+\sum_{j=1}^{\lfloor 3s \rfloor} \frac{|N_j^d(p)|}{j} \in O_{d,\alpha,\Gamma}(n^{\eta(d-1)}).
\end{equation}

Let $z \in B^d(3r)$ and $\varphi \in S^{d-1}$ be chosen independently and uniformly at random. 
Since $s \in [1, r]$ and $t\in (0,s]$, it follows from Lemma~\ref{lem:probability} that
\[
\Pr\left[H_{s,t}(z,\varphi) \cap P = \{p\}\right]
\geq c_1\frac{t\cdot s^{d-1}}{n^{\gamma d}}
-C_1\frac{t^2\cdot s^{d-1}}{n^{\gamma d}}
\left(|N_0^d(p)|+\sum_{j=1}^{\lfloor 3s \rfloor} \frac{|N_j^d(p)|}{j}\right),
\]
where $c_1=c_1(d,\alpha)>0$ and $C_1=C_1(d,\alpha)>0$.
Combining this estimate with~\eqref{eq-AbelSum} yields
\[
\Pr\left[H_{s,t}(z,\varphi) \cap P = \{p\}\right]
\geq c_1\frac{t\cdot s^{d-1}}{ n^{\gamma d}}
-C_2\frac{t^2\cdot s^{d-1}}{n^{\gamma d}}\cdot n^{\eta(d-1)},
\]
where $C_2=C_2(d,\alpha,\Gamma)>0$.
Now observe that, by the choice of $t$, we can choose $c=c(\alpha,\Gamma,d)>0$ large enough so that $C_2t n^{\eta(d-1)}=C_2/c\leq c_1/2$, resulting in
\begin{align*}
\Pr\left[H_{s,t}(z,\varphi) \cap P = \{p\}\right]  &\geq \frac{c_1}{2}\frac{t s^{d-1}}{ n^{\gamma d}}\\
&\in \Omega_{d,\alpha,\Gamma}\left(n^{\frac{(d-1)^2\eta\Gamma}{1-\Gamma} - \eta(d-1) -\gamma d}\right)
= \Omega_{d,\alpha,\Gamma}\left(n^{-\frac{\gamma(d+1)}{1+\Gamma}}\right).
\end{align*}

Observe that the events $H_{s,t}(z,\varphi) \cap P = \{p\}$ are pairwise disjoint and thus
\begin{align*}
\Pr\left[|H_{s,t}(z,\varphi) \cap P| = 1\right] = \sum_{p \in P} \Pr\left[H_{s,t}(z,\varphi) \cap P = \{p\}\right]
\in \Omega_{d,\alpha,\Gamma}\left(n^{1-\frac{\gamma(d+1)}{1+\Gamma}}\right).
\end{align*}

Let $h = t + r - \sqrt{r^2 - s^2}$.
Since $s>t>0$ and $s/r\to 0$, we have $s \le \varepsilon_0 r$ for a sufficiently small constant $\varepsilon_0 = \varepsilon_0(d) > 0$ and all sufficiently large $n$. Thus, by Lemma~\ref{lem:place R}, there exists a family $\mathcal{H}$ of $N \in \Omega_d((r/h)^{(d-1)/2})$ pairwise disjoint hypercylinders $H_1,\dots,H_N$ attached to $B^d(r)$ from the inside such that each $H_i$ is a congruent copy of $H_{s,t}$ and every set obtained by choosing at most one point from each hypercylinder $H_i$ is in convex position.
By~\eqref{eq-rst}, we 
have $s^2 \in O_{d,\alpha,\Gamma}(rt)$ and thus
\[h = t + r - \sqrt{r^2 - s^2} = t + \frac{s^2}{r+\sqrt{r^2-s^2}} \leq t + \frac{s^2}{r}  \in O_{d,\alpha,\Gamma}(t),\]
and, consequently, 
$
N \in \Omega_{d} \left(\left(\frac{r}{h}\right)^{\frac{d-1}{2}}\right) = \Omega_{d,\alpha,\Gamma} \left(\left(\frac{n^\gamma}{t}\right)^{\frac{d-1}{2}}\right).
$

For $y \in B^d(4r)$ and $R \in SO(d)$, we use $\mathcal{H}(y,R)$ to denote the congruent copy of $\mathcal{H}$ obtained by applying the rotation $R$ and then mapping the origin to $y$.
We also write $H_i(y,R)$ for the congruent copy of $H_i$ in $\mathcal{H}(y,R)$ obtained by these transformations.

\begin{figure}[htbp]
\centering
\input{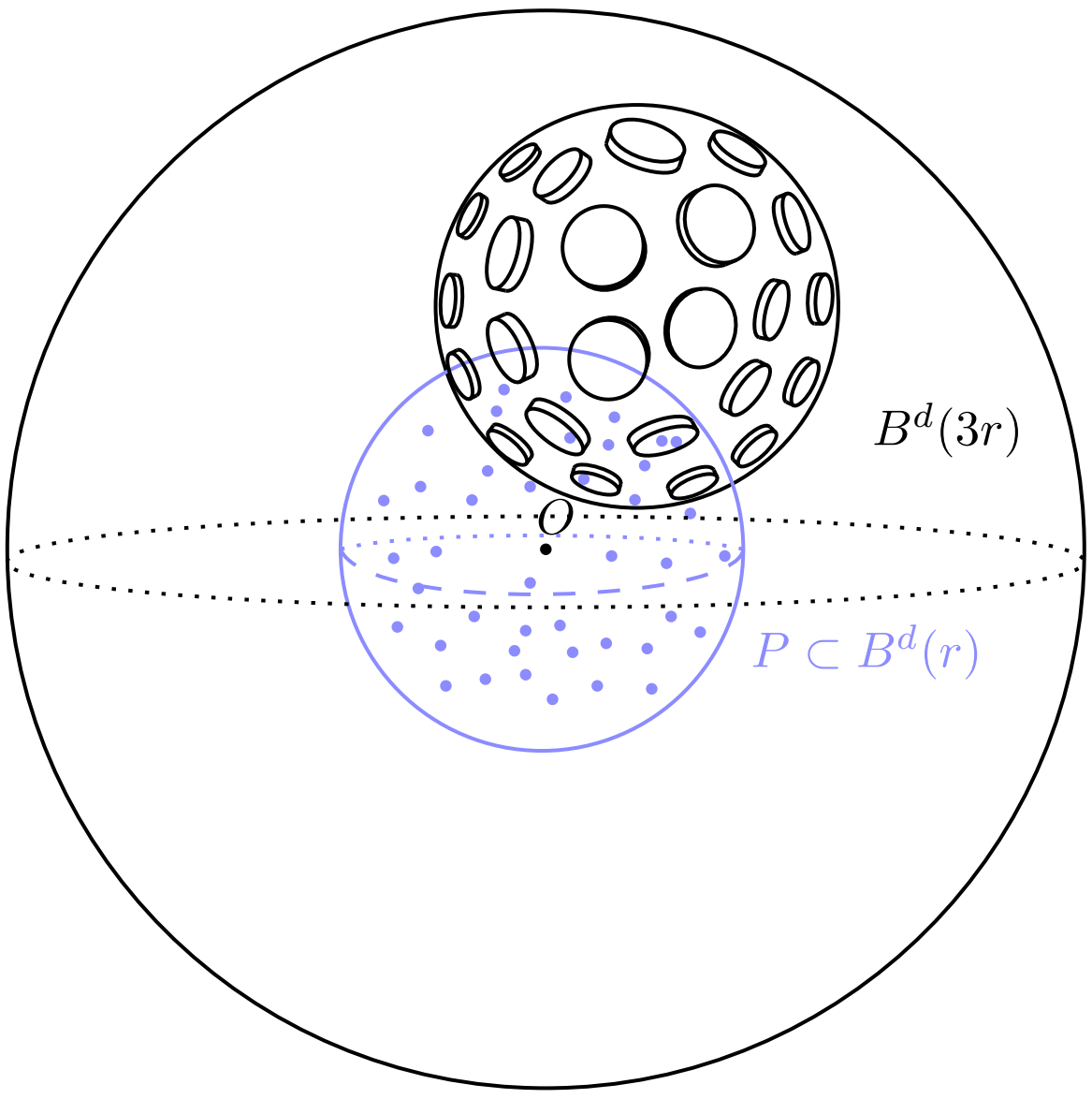}
\caption{An illustration of the proof of Theorem~\ref{thm:regular}.}
\label{fig:twospheres}
\end{figure}

Now, fix one of the copies $H_i$ of $H_{s,t}$ in $\mathcal{H}$.
Let $a_i$ be the centroid of $H_i$ and let $u_i\in S^{d-1}$ be the direction of its axis; see Figure~\ref{fig:twospheres}.
Note that $\|a_i\|_2\leq r$.
Choose $y$ uniformly at random from $B^d(4r)$ and $R$ independently and uniformly at random from $SO(d)$.
For a fixed $R$, the centroid $y+Ra_i$ of $H_i(y,R)$ is uniformly distributed in $B^d(Ra_i,4r)$, which contains $B^d(3r)$.
Moreover, $Ru_i$ is uniformly distributed on $S^{d-1}$.
Consequently,
\begin{align*}
\Pr\left[|H_i(y,R)\cap P|=1\right]
&\geq \frac{\vol(B^d(3r))}{\vol(B^d(4r))}
\cdot \Pr\left[|H_{s,t}(z,\varphi)\cap P|=1\right]\\
&=\left(\frac{3}{4}\right)^d
\cdot \Pr\left[|H_{s,t}(z,\varphi)\cap P|=1\right].
\end{align*}

Thus, the expected number of hypercylinders from $\mathcal{H}(y,R)$ with at least one point from~$P$ inside is at least
\begin{align*}
\left(\frac{3}{4}\right)^d\cdot &|\mathcal{H}| \cdot \Pr\left[|H_{s,t}(z,\varphi) \cap P| = 1 \right] 
\in \Omega_{d,\alpha,\Gamma} \left(\left(\frac{n^\gamma}{t}\right)^{\frac{d-1}{2}}\right) \cdot 
\Omega_{d,\alpha,\Gamma}\left(n^{1-\frac{\gamma(d+1)}{1+\Gamma}}\right) \\
&= \Omega_{d,\alpha,\Gamma} \left(\left(n^{\frac{2\gamma}{1+\Gamma}}\right)^{\frac{d-1}{2}}\right) \cdot 
\Omega_{d,\alpha,\Gamma}\left(n^{1-\frac{\gamma(d+1)}{1+\Gamma}}\right) 
= \Omega_{d,\alpha,\Gamma}(n^{1-\frac{2\gamma}{1+\Gamma}}),
\end{align*}
where we used the choice of $t$, $\eta$, and $r$.
It follows that there are $y\in B^d(4r)$ and $R\in SO(d)$ for which at least $\beta n^{1-\frac{2\gamma}{1+\Gamma}}$ hypercylinders from $\mathcal{H}(y,R)$ contain a point of $P$, for some constant $\beta = \beta(d,\alpha,\Gamma) > 0$.
Choosing one point of $P$ from each such hypercylinder and using the choice of $\mathcal{H}$, we obtain at least $\beta n^{1-\frac{2\gamma}{1+\Gamma}}$ points of $P$ in convex position.
\end{proof}

\section{Proof of Theorem~\ref{thm:main}}

We now show that, for every integer $d \geq 2$ and all real numbers $\alpha > 0$ and $\gamma \in [\frac{1}{d},1)$, there exist $\beta = \beta (d, \alpha, \gamma) > 0$ and $\varepsilon = \varepsilon(d,\gamma)>0$ such that each set $P$ of $n$ points in $\mathbb{R}^d$ 
with $\Delta(P) \leq \alpha n^{\gamma}$ contains $\beta n^{\varepsilon}$ points in convex position.

\subparagraph{Proof overview}
The main idea is that if a point set $P$ satisfies $\Delta(P) \le \alpha n^\gamma$ for some $\alpha>0$, then either $P$ is $\Gamma$-regular for some $\Gamma<\gamma$ or we have a large point set with a small spread.
If the former happens, we apply Theorem~\ref{thm:regular}; otherwise we inductively apply Theorem~\ref{thm:main} to the smaller but denser set.
To iterate the whole process, we partition the interval $[\frac{1}{d},1)$, and at each step we get a version of Theorem~\ref{thm:main}, which works for larger $\gamma$ than before.

\begin{proof}[Proof of Theorem~\ref{thm:main}]
Let an integer $d \geq 2$ and real numbers $\alpha > 0$, $\gamma \in [1/d,1)$ be given.
Set $\gamma_0 = \frac{1}{d}$ and $\varepsilon_0 = \frac{d-1}{d+1}$.
For a positive integer $k \geq 1$, we recursively define
\[
\gamma_k = \frac{(d-1)(1+\gamma_{k-1})}{(1-\gamma_{k-1})\varepsilon_{k-1} + 2(d-1)}, \text{ and }\varepsilon_k = \frac{(1-\gamma_{k-1})\varepsilon_{k-1}}{(1-\gamma_{k-1})\varepsilon_{k-1} + 2(d-1)}.
\]

Now, the following technical claim is easy to check. 

\begin{claim} \label{claim:converges}
    The sequence $(\gamma_k)_{k=0}^\infty$ is strictly increasing and converges to $1$. 
\end{claim}

Now, since $\gamma_0 = 1/d$ and the sequence $(\gamma_k)_{k=0}^\infty$ strictly increases to $1$, the intervals $(\gamma_{k-1}, \gamma_k]$ partition the interval $(1/d, 1)$.
For every $\gamma \in (1/d,1)$, there is therefore a unique integer $k \geq 1$ such that $\gamma \in (\gamma_{k-1},\gamma_k]$.
We set $\varepsilon(d,1/d)=\varepsilon_0$ and use such a $k$ to define
\[
\varepsilon(d,\gamma) = \frac{\gamma(1-\gamma_{k-1})}{(d-1)(1+\gamma_{k-1})} \varepsilon_{k-1}
\]
for $\gamma\in(1/d,1)$. Again, the following claim is straightforward to check.

\begin{claim}
For all $k\ge 1$, we have $\varepsilon(d,\gamma_{k-1}) = \varepsilon_{k-1}$.
\end{claim}

Let $P$ be a set of $n$ points in $\mathbb{R}^d$ 
with $\Delta(P) \le \alpha n^\gamma$.
We now proceed by induction on $k \geq 1$ and distinguish cases where $\gamma \in (\gamma_{k-1},\gamma_k]$.
The case $\gamma=\frac{1}{d}$ follows from Theorem~\ref{thm:regular} with $\gamma=\Gamma=1/d$, since every point set is $1/d$-regular.
For the base case $k=1$, let
$\gamma \in (\gamma_0,\gamma_1]
= (1/d,(d+1)^2/(2d^2+3d-1)]$.
By~\eqref{eq-minSpread}, $P$ is $1/d$-regular.
Thus, Theorem~\ref{thm:regular} with $\Gamma=1/d$ guarantees,
for every sufficiently large $n$, a subset of $P$ in convex
position of size at least $\beta n^{1-\frac{2d\gamma}{d+1}}$
for some constant $\beta=\beta(d,\alpha)>0$.
Since $\gamma\leq\gamma_1$, we have
\[
1-\frac{2d\gamma}{d+1}
\geq \frac{\gamma(d-1)}{(d+1)^2}
=\varepsilon(d,\gamma),
\]
where the equality follows from the definition of
$\varepsilon(d,\gamma)$.
This proves the base case.

For the induction step, assume $k \geq 2$ and that the statement holds for sets satisfying the conditions for $k-1$.
Let $\gamma \in (\gamma_{k-1}, \gamma_k]$.
We set $\Gamma = \gamma_{k-1}$, and we distinguish two cases.
First, if $P$ is $\Gamma$-regular, then Theorem~\ref{thm:regular} applied with $\Gamma = \gamma_{k-1}$ gives a constant $\beta' = \beta'(d,\alpha,\gamma_{k-1})>0$ and a subset in convex position of size $\beta' n^{1 - \frac{2\gamma}{1+\gamma_{k-1}}} \ge \beta n^{1 - \frac{2\gamma}{1+\gamma_{k-1}}}$, if $\beta \leq \beta'$.
Second, if $P$ is not $\Gamma$-regular, then there exists a subset $Q$ of $P$ satisfying $|Q| \ge n^{\frac{\gamma(1-\gamma_{k-1})}{(d-1)(1+\gamma_{k-1})}}$ and $\Delta(Q) < |Q|^{\gamma_{k-1}}/3$.
The induction hypothesis applied to $Q$ with exponent $\gamma_{k-1}$ gives a subset in convex position of size at least $\beta'' |Q|^{\varepsilon(d,\gamma_{k-1})}=\beta'' |Q|^{\varepsilon_{k-1}}$ for a constant $\beta''=\beta''(d,\gamma_{k-1})>0$, where we used $\varepsilon(d,\gamma_{k-1}) = \varepsilon_{k-1}$.
Substituting the lower bound for $|Q|$ thus yields a subset in convex position of size at least
\[
\beta'' \left( n^{\frac{\gamma(1-\gamma_{k-1})}{(d-1)(1+\gamma_{k-1})}} \right)^{\varepsilon_{k-1}} = \beta'' n^{\frac{\gamma(1-\gamma_{k-1})}{(d-1)(1+\gamma_{k-1})} \varepsilon_{k-1}} = \beta'' n^{\varepsilon(d,\gamma)},
\]
according to the definition of $\varepsilon(d,\gamma)$.
It remains to verify that the exponent $1-\frac{2\gamma}{1+\gamma_{k-1}}$ from the $\Gamma$-regular case is never strictly less than $\varepsilon(d,\gamma)$.
Since $\gamma \leq \gamma_k$, we have
\[
1 - \frac{2\gamma}{1+\gamma_{k-1}} \geq 1 - \frac{2\gamma_k}{1+\gamma_{k-1}} = \frac{\gamma_k (1-\gamma_{k-1})}{(d-1)(1+\gamma_{k-1})} \varepsilon_{k-1} = \varepsilon_k,
\]
where the two equalities use the definition of $\gamma_k$ and $\varepsilon_k$, respectively.
Moreover, by the definition of $\varepsilon(d,\gamma)$ and the inequality $\gamma\leq\gamma_k$, we have
\[
\varepsilon(d,\gamma)
\leq \frac{\gamma_k(1-\gamma_{k-1})}{(d-1)(1+\gamma_{k-1})}\varepsilon_{k-1}
=\varepsilon_k.
\]
Thus, in both cases, we find a subset in convex position of size at least $\beta n^{\varepsilon(d,\gamma)}$ if $\beta \leq \min\{\beta',\beta''\}$ for every sufficiently large $n$, completing the induction. Decreasing $\beta$ if necessary covers the finitely many smaller positive values of $n$.
\end{proof}

\section{Proof of Theorem \ref{thm:approximation}}

Here, we analyze the algorithm obtained in the proof of Theorem \ref{thm:main} and prove that its approximation factor is $\Omega(n^{\varepsilon(d,\gamma)-\min\{1,\gamma(d-1)\}})$, where $\varepsilon(d,\gamma)$ is the value from Theorem~\ref{thm:main}.

We are given a set $P$ of $n$ points in $\mathbb{R}^d$ satisfying $\Delta(P)\le \alpha n^\gamma$ for fixed $\alpha \geq 1/3$ and $\gamma\in [\frac{1}{d},1)$. Sets below a sufficiently large constant size are handled by returning one point. Otherwise, we normalize the minimum pairwise distance to $1$ and translate a point of $P$ to the origin, so that $P\subset B^d(r)$ for $r=\alpha n^\gamma$. We work in the real-RAM model with uniform sampling from balls and Haar-uniform sampling from $SO(d)$.
As in the proof of Theorem~\ref{thm:main}, let $\gamma_0 = \frac{1}{d}$ and $\varepsilon_0=\frac{d-1}{d+1}$ and, for each positive integer $k$, define $\gamma_k = \frac{(d-1)(1+\gamma_{k-1})}{(1-\gamma_{k-1})\varepsilon_{k-1}+2(d-1)}$ and $\varepsilon_k=\frac{(1-\gamma_{k-1})\varepsilon_{k-1}}{(1-\gamma_{k-1})\varepsilon_{k-1}+2(d-1)}$.
Let $k'=0$ if $\gamma=1/d$, and otherwise choose a positive integer $k'$ such that $\gamma\in(\gamma_{k'-1},\gamma_{k'}]$. Then, the algorithm proceeds in the following two phases.

\subparagraph{Phase 1 - Regularity checks}
For a point set $P$, which is normalized so that the minimum distance between two of its points is 1, we use the following condition:
\begin{equation}\label{eq:diameter-certificate}
    \diam(Q)\geq \frac{1}{6}|Q|^\Gamma
    \qquad\text{for every }Q\subseteq P\text{ with }|Q|\geq m(n,\gamma,\Gamma),
\end{equation}
where $\diam(Q)$ denotes the diameter of $Q$. 
First, we let $P_0=P$ and $g_0=\gamma$. 
At step $i \geq 0$, we put $n_i=|P_i|$ and we normalize $P_i$. 
If $g_i=1/d$, then we set $\Gamma_i=1/d$; otherwise, we set $\Gamma_i=\gamma_{k-1}$ for the unique $k$ satisfying $g_i\in(\gamma_{k-1},\gamma_k]$.  
We apply Lemma~\ref{lem:regularitycheck} to $P_i$ with parameters $(g_i,\Gamma_i)$.
If it certifies condition~\eqref{eq:diameter-certificate}
with $(P,n,\gamma,\Gamma)=(P_i,n_i,g_i,\Gamma_i)$,
then we proceed to Phase 2.
Otherwise, it returns $Q\subseteq P_i$ satisfying
$
    |Q|\geq n_i^{\frac{g_i(1-\Gamma_i)}{(d-1)(1+\Gamma_i)}}
$
and 
$\Delta(Q)<\frac{|Q|^{\Gamma_i}}{3}.
$
We then set $P_{i+1}=Q$ and $g_{i+1}=\Gamma_i$ and proceed with step $i+1$. 
There are at most $k'+1$ steps, as the second outcome is impossible for $\Gamma_i=1/d$, since every point set is $\frac{1}{d}$-regular.

\subparagraph{Phase 2 - Randomized rotation and range searching}
In this phase, we relabel the current point set and its parameters as $P,n,\alpha,\gamma,\Gamma$. 
Thus, the set $P$ is normalized, satisfies~\eqref{eq:diameter-certificate}, and has spread $\Delta(P) \leq \alpha n^\gamma$, where $\Gamma\in[\frac{1}{d},\gamma]$. 
After translating a point of $P$ to the origin,
we have $P\subseteq B^d(r)$.
The choices of $\Gamma_i$ in Phase~1 ensure that $a:=1-2\gamma/(1+\Gamma)>0$.
As in the proof of Theorem \ref{thm:regular}, we set
\[
    r=\alpha n^\gamma,\qquad
    s=\alpha n^{\frac{\gamma\Gamma}{1+\Gamma}},\qquad
    t=\frac{1}{c n^{\frac{\gamma(1-\Gamma)}{1+\Gamma}}},\qquad
    h=t+r-\sqrt{r^2-s^2},
\]
where $c>0$ is a sufficiently large constant.

Let $C = \{x \in \mathbb{R}^d \colon \|x\|_2=r\}$. As in Lemma \ref{lem:place R}, we implicitly construct a packing of
\[
    N \in \Theta_{d,\alpha,\Gamma}((r/h)^{(d-1)/2})=\Theta_{d,\alpha,\Gamma}(n^{\gamma(d-1)/(1+\Gamma)})
\]
hypercylinders attached to $C$ from the inside, each contained in a disjoint solid spherical cap. Choosing at most one point from each cap gives a set in convex position. 
We then consider independent trials, where, in each trial, we sample a center $y$ uniformly from $B^d(4r)$ and, independently, a Haar-uniform rotation $R\in SO(d)$. 
We then apply $x\mapsto y+Rx$ to the packing and let $X$ be the number of caps containing a point of $P$. The proof of Theorem~\ref{thm:regular}, using \eqref{eq:diameter-certificate}, gives $\mathbb{E}[X]\geq b n^a$ for a constant $b>0$. 
We note that the proof indeed remains valid under the weaker condition~\eqref{eq:diameter-certificate}, as regularity is used there only to bound the cardinalities of $P\cap B^d(p,j+1)$ using their diameters, which are at most $2(j+1)$.
Since $0\leq X\leq n$, we have
$
\Pr[X\geq b n^a/2]\geq \frac{b}{2}n^{a-1}.
$
We repeat these trials until $X\geq b n^a/2$, when we then return one point from each occupied cap. 
Note that the expected number of trials is in $O_{d,\alpha,\Gamma}(n^{1-a})$.

\paragraph*{Runtime analysis}

We now analyze the running time of our algorithm. 
We begin by analyzing Phase 1. 

\begin{lemma}
\label{lem:regularitycheck}
For each $d\geq 2$ and all $\alpha>0$, $\gamma\in[\frac{1}{d},1)$, and $\Gamma\in[\frac{1}{d},\gamma]$, there is an algorithm that, given a normalized set $P\subset\mathbb{R}^d$ of $n\geq2$ points with $\Delta(P)\leq\alpha n^\gamma$, in $O_d(n^2\log n)$ time either certifies \eqref{eq:diameter-certificate} or outputs $Q\subseteq P$ with $|Q|\geq m(n,\gamma,\Gamma)$ and $\Delta(Q)<\frac{|Q|^\Gamma}{3}$.
\end{lemma}
\begin{proof}
For $p\in P$ and $k\in[n]$, let $r_k(p)$ be the distance to the $k$th nearest point of $P$, counting $p$ itself and breaking ties arbitrarily. 
We also define $R_k(P)=\min_{p\in P}r_k(p)$ and
$D_k(P)=\min_{\substack{Q\subseteq P\\|Q|=k}}\diam(Q)$.
Thus, $R_k(P)$ is the minimum radius of a closed ball centered at a point of $P$ containing at least $k$ points. 
By the triangle inequality, for each $k\in[n]$, we have $R_k(P)\leq D_k(P)\leq2R_k(P)$.
For $m=m(n,\gamma,\Gamma)$, we define
\[
    \widetilde\rho_{\gamma,\Gamma}(P)
      =\min_{\lceil m\rceil\leq k\leq n}\frac{R_k(P)}{k^\Gamma},
    \qquad
    \widehat\rho_{\gamma,\Gamma}(P)
      =\min_{\lceil m\rceil\leq k\leq n}\frac{D_k(P)}{k^\Gamma}
\]
and note that 
 $\widetilde\rho_{\gamma,\Gamma}(P)\leq\widehat\rho_{\gamma,\Gamma}(P)\leq2\widetilde\rho_{\gamma,\Gamma}(P)$, as $R_k(P)\leq D_k(P)\leq2R_k(P)$ for each $k \in [n]$.

We compute all pairwise distances and sort the $n$ lists to obtain $\widetilde\rho_{\gamma,\Gamma}(P)$ in $O_d(n^2\log n)$ time.
If $\widetilde\rho_{\gamma,\Gamma}(P)\geq\frac{1}{6}$, then the bounds on $\widehat\rho_{\gamma,\Gamma}(P)$ certify \eqref{eq:diameter-certificate}.
Otherwise, let $(p,k)$ attain the minimum and return the $k$ nearest points to $p$, including $p$. 
These points form a set $Q$ with $|Q|=k\geq m$ and
$\Delta(Q)\leq\diam(Q)\leq2r_k(p)<k^\Gamma/3$,
as the minimum pairwise distance in $Q$ is at least $1$.
\end{proof}

We perform at most $k'+1=O_{d,\gamma}(1)$ checks, including the distance computations needed for each normalization. Thus, Phase 1 requires $O_{d,\gamma}(n^2\log n)$ time.

For Phase 2, we have to avoid enumerating all $N \in \Theta_{d,\alpha,\Gamma}(n^{\gamma(d-1)/(1+\Gamma)})$ caps, as the exponent might be larger than 2. 
We set $\delta=\sqrt{2h/r}$ and we use cap directions
$u(v)=\frac{(v,1)}{\sqrt{1+\|v\|^2}}$ for $v\in(\lambda\mathbb{Z})^{d-1}\cap[-1,1]^{d-1}$, where $\lambda=16d\delta$.
The inverse of $v\mapsto u(v)$ on $u([-1,1]^{d-1})$
is $2d$-Lipschitz, so distinct cap directions
are at least $8\delta$ apart. 
Thus, the caps are disjoint, and their number is in $\Theta_d(\delta^{-(d-1)})$, as required. 
We store only $\lambda$ and the index bounds.
For a point $p$, we compute $w=R^{-1}(p-y)$ and discard it if $\|w\|>r$ or $w_d\leq0$. If $w$ lies in a cap with direction $u(v)$, then $\|w/\|w\|-u(v)\|\leq\delta$. For sufficiently large $n$, this gives $\|w'/w_d-v\|\leq4d\delta=\lambda/4$, where $w'=(w_1,\ldots,w_{d-1})$. 
Hence rounding the coordinates of $w'/w_d$ to multiples
of $\lambda$ gives the only possible cap index $v$.
We check that $v\in[-1,1]^{d-1}$ and that
$\langle w,u(v)\rangle\geq r-h$.
Locating grid indices by binary search and storing one representative per occupied cap in a balanced search tree runs each trial in $O_d(n\log n)$ time. Consequently, Phase 2 takes $O_{d,\alpha,\Gamma}(n^{2-a}\log n)$ expected time, and the total expected time is $O_{d,\alpha,\gamma}(n^2\log n)$.

\paragraph*{Approximation ratio}

To determine the approximation ratio, we use some auxiliary results and definitions.
For two subsets $X,Y$ of $\mathbb{R}^d$, denote their Minkowski sum by $X+Y=\{x+y:x\in X,y\in Y\}$.
For an integer $m \geq  0$, we write $\kappa_m$ to denote the volume of the unit ball in $\mathbb{R}^m$, where we set $\kappa_0=1$.
We use the following result, called the \emph{Minkowski-Steiner formula}; see~\cite[Section 5]{steinerminkowski}.

\begin{lemma}[Minkowski-Steiner formula, \cite{steinerminkowski}]
\label{lem-MinkowskiSteiner}
Let $A$ be a nonempty compact convex set in~$\mathbb{R}^d$ and let $V_j(A)$ be the $j$th intrinsic volume of $A$. 
Then, for every $t>0$,
\[
    \vol_d(A+B^d(t))=\sum_{j=0}^d t^{d-j}\kappa_{d-j}V_j(A).
\]
\end{lemma}
 
We do not state the exact definition of the intrinsic volumes of a convex body $A$ (which can be found in \cite{steinerminkowski}), as the only important property of the $i$th intrinsic volume  $V_i$ that we use is its monotonicity under inclusion. 
That is, if $A,B$ are two nonempty compact convex sets in $\mathbb{R}^d$ satisfying $A\subseteq B$, then, for all $i\in \{0,\dots,d\}$, we have $V_i(A) \le V_i(B)$.

We also use the following generalization of Theorem~3.2 from~\cite{Alon1989}. 

\begin{lemma} \label{lem:opt}
    For every $d\ge 2$, $\alpha>0$, and $\gamma\in [\frac{1}{d},1)$, and each set $P$ of $n$ points in $\mathbb{R}^d$ with $\Delta(P) \le \alpha n^\gamma$, the maximum number of points of $P$ in convex position is in $O_{d,\alpha}(n^{\gamma(d-1)})$. 
\end{lemma}
\begin{proof}
The case $n=1$ is immediate. 
For $n \geq 2$, we normalize the minimum pairwise distance in $P$ to $1$ and place $P$ inside $B^d(R)$ with $R=\alpha n^\gamma\geq1$. Let $Q$ be a maximum-size subset of $P$ in convex position and let $K=\operatorname{conv}(Q)\subset B^d(R)$. For every $q\in Q$, choose a supporting hyperplane $H_q$ of $K$ at $q$, and let $H_q^+$ be the open halfspace disjoint from $K$.
We then set $D_q=H_q^+\cap\operatorname{int}B^d(q,\frac12)$; see Figure \ref{fig:Dqfigure}. Since the minimum distance between two points in $Q$ is at least $1$, we have $D_q\cap D_{q'} = \emptyset$ for any two distinct $q,q'\in Q$.
Moreover, each set $D_q$ has volume $\kappa_d/2^{d+1}$ and is contained in $(K+B^d(\frac12))\setminus K$.

\begin{figure}[ht]
\centering
\includegraphics[scale=0.7]{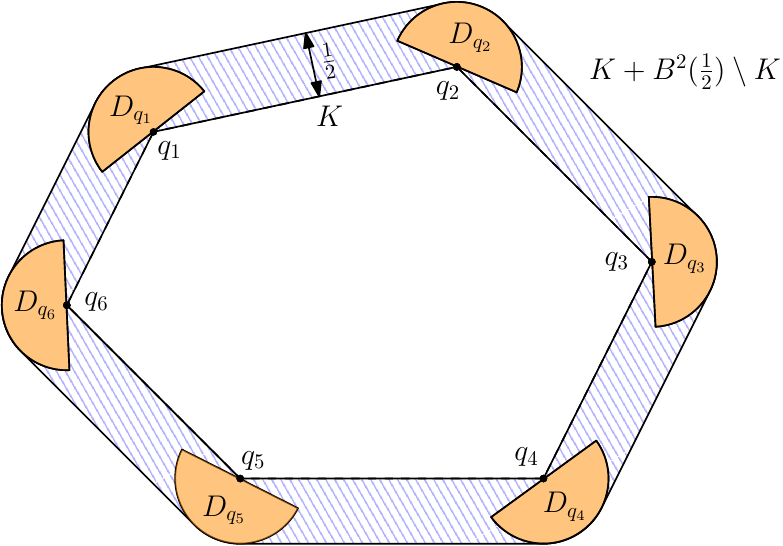}
\caption{An illustration of the proof of Lemma \ref{lem:opt} in the plane.}
\label{fig:Dqfigure}
\end{figure}

By Lemma \ref{lem-MinkowskiSteiner} and by the monotonicity of the intrinsic volumes, we obtain
\begin{align*}
    \frac{|Q|\kappa_d}{2^{d+1}}
    &\leq \vol_d(K+B^d(\tfrac12))-\vol_d(K)
    =\sum_{j=0}^{d-1}\frac{\kappa_{d-j}}{2^{d-j}}V_j(K)
    \leq\sum_{j=0}^{d-1}\frac{\kappa_{d-j}}{2^{d-j}}V_j(B^d(R))\\
    &=\kappa_d\big((R+\tfrac12)^d-R^d\big).
\end{align*}
Hence $|Q|\leq2^{d+1}((R+\frac12)^d-R^d) \in O_d(R^{d-1})=O_{d,\alpha}(n^{\gamma(d-1)})$.
\end{proof}

\begin{proof}[Proof of Theorem \ref{thm:approximation}]
The induction in the proof of Theorem \ref{thm:main} applies to Phase 1, so a certificate yields $\Omega(n_i^{1-2g_i/(1+\Gamma_i)})$ points in Phase 2, while a returned subset has $|Q|\geq n_i^{g_i(1-\Gamma_i)/((d-1)(1+\Gamma_i))}$ and spread below $|Q|^{\Gamma_i}/3$. 
Thus, the algorithm returns $\Omega_{d,\alpha,\gamma}(n^{\varepsilon(d,\gamma)})$ points in convex position. By Lemma \ref{lem:opt} and by $|Q|\leq n$, the optimum is $O_{d,\alpha}(n^{\min\{1,\gamma(d-1)\}})$. Therefore, the approximation ratio is $\Omega_{d,\alpha,\gamma}(n^{\varepsilon(d,\gamma)-\min\{1,\gamma(d-1)\}})$, as claimed.  
\end{proof}

\bibliography{bibliography}
\appendix
\inappendixtrue

\section{AI statement} 

We used ChatGPT Astra to improve the readability of the manuscript and to check for errors. 
We also used it to obtain the proof of Theorem~\ref{thm:hardness} and to improve the bound on $\varepsilon(d,\gamma)$. 
All other results were proved without AI assistance. 
All AI-generated content used in the manuscript was rewritten and verified by the authors. 
All authors are human and take full responsibility for the integrity, accuracy, originality, and copyright compliance of the submission.

\section{Missing details from the proof of Theorem \ref{thm:regular}}
\label{sec-appendixB}
\begin{figure}[htbp]
    \centering
    \tikzset{every picture/.style={line width=0.75pt}} 

\begin{tikzpicture}[x=0.75pt,y=0.75pt,yscale=-0.7,xscale=0.7]

\draw  [dash pattern={on 0.84pt off 2.51pt}]  (244.15,183.2) .. controls (272.67,174.41) and (491.46,338.83) .. (488.83,364.05) ;
\draw  [dash pattern={on 0.84pt off 2.51pt}]  (166.68,129.37) .. controls (192.4,90.37) and (580.62,362.51) .. (564.21,423.21) ;
\draw    (166.68,129.37) .. controls (140.55,174.9) and (529.28,463.1) .. (564.21,423.21) ;
\draw  [draw opacity=0] (141.35,134.03) .. controls (221.81,106.88) and (329.95,127.09) .. (422.46,194.65) .. controls (519.76,265.71) and (572.58,369.28) .. (565.48,457.32) -- (295.78,368.75) -- cycle ; \draw   (141.35,134.03) .. controls (221.81,106.88) and (329.95,127.09) .. (422.46,194.65) .. controls (519.76,265.71) and (572.58,369.28) .. (565.48,457.32) ;  
\draw    (175.76,55.9) -- (140.07,103.79) ;
\draw [shift={(138.87,105.4)}, rotate = 306.69] [color={rgb, 255:red, 0; green, 0; blue, 0 }  ][line width=0.75]    (10.93,-3.29) .. controls (6.95,-1.4) and (3.31,-0.3) .. (0,0) .. controls (3.31,0.3) and (6.95,1.4) .. (10.93,3.29)   ;
\draw [shift={(176.95,54.3)}, rotate = 126.69] [color={rgb, 255:red, 0; green, 0; blue, 0 }  ][line width=0.75]    (10.93,-3.29) .. controls (6.95,-1.4) and (3.31,-0.3) .. (0,0) .. controls (3.31,0.3) and (6.95,1.4) .. (10.93,3.29)   ;
\draw [color={rgb, 255:red, 155; green, 155; blue, 155 }  ,draw opacity=1 ]   (671.13,379.16) -- (190.5,22.84) ;
\draw [color={rgb, 255:red, 155; green, 155; blue, 155 }  ,draw opacity=1 ]   (614.37,455.95) -- (366.79,273.58) ;
\draw    (443.8,173.3) -- (562.39,261.17) ;
\draw [shift={(564,262.36)}, rotate = 216.54] [color={rgb, 255:red, 0; green, 0; blue, 0 }  ][line width=0.75]    (10.93,-3.29) .. controls (6.95,-1.4) and (3.31,-0.3) .. (0,0) .. controls (3.31,0.3) and (6.95,1.4) .. (10.93,3.29)   ;
\draw [shift={(442.2,172.11)}, rotate = 36.54] [color={rgb, 255:red, 0; green, 0; blue, 0 }  ][line width=0.75]    (10.93,-3.29) .. controls (6.95,-1.4) and (3.31,-0.3) .. (0,0) .. controls (3.31,0.3) and (6.95,1.4) .. (10.93,3.29)   ;
\draw [color={rgb, 255:red, 155; green, 155; blue, 155 }  ,draw opacity=1 ]   (526.41,313.21) -- (572.83,250.54) ;
\draw [color={rgb, 255:red, 155; green, 155; blue, 155 }  ,draw opacity=1 ]   (404.61,222.96) -- (450.7,160.89) ;
\draw    (195.81,28.78) -- (178.14,52.69) ;
\draw [shift={(176.95,54.3)}, rotate = 306.47] [color={rgb, 255:red, 0; green, 0; blue, 0 }  ][line width=0.75]    (10.93,-3.29) .. controls (6.95,-1.4) and (3.31,-0.3) .. (0,0) .. controls (3.31,0.3) and (6.95,1.4) .. (10.93,3.29)   ;
\draw [shift={(197,27.17)}, rotate = 126.47] [color={rgb, 255:red, 0; green, 0; blue, 0 }  ][line width=0.75]    (10.93,-3.29) .. controls (6.95,-1.4) and (3.31,-0.3) .. (0,0) .. controls (3.31,0.3) and (6.95,1.4) .. (10.93,3.29)   ;
\draw  [dash pattern={on 0.84pt off 2.51pt}]  (281.74,132.35) .. controls (310.25,123.57) and (529.04,287.98) .. (526.41,313.21) ;
\draw    (244.15,183.2) .. controls (236.51,205.88) and (464.09,374.1) .. (488.83,364.05) ;
\draw    (281.74,132.35) -- (244.15,183.2) ;
\draw    (526.41,313.21) -- (488.83,364.05) ;
\draw    (281.74,132.35) .. controls (274.1,155.04) and (501.68,323.25) .. (526.41,313.21) ;
\draw [color={rgb, 255:red, 155; green, 155; blue, 155 }  ,draw opacity=1 ]   (366.79,273.58) -- (128.75,97.63) ;
\draw [color={rgb, 255:red, 155; green, 155; blue, 155 }  ,draw opacity=1 ]   (404.61,222.96) -- (167.2,46.46) ;
\draw    (655.12,370.53) -- (600.82,443.45) ;
\draw [shift={(599.62,445.06)}, rotate = 306.67] [color={rgb, 255:red, 0; green, 0; blue, 0 }  ][line width=0.75]    (10.93,-3.29) .. controls (6.95,-1.4) and (3.31,-0.3) .. (0,0) .. controls (3.31,0.3) and (6.95,1.4) .. (10.93,3.29)   ;
\draw [shift={(656.31,368.92)}, rotate = 126.67] [color={rgb, 255:red, 0; green, 0; blue, 0 }  ][line width=0.75]    (10.93,-3.29) .. controls (6.95,-1.4) and (3.31,-0.3) .. (0,0) .. controls (3.31,0.3) and (6.95,1.4) .. (10.93,3.29)   ;
\draw  [dash pattern={on 0.84pt off 2.51pt}]  (129.69,138.43) -- (141.35,134.03) ;
\draw  [dash pattern={on 0.84pt off 2.51pt}]  (563.94,469.36) -- (565.48,457.32) ;
\draw  [draw opacity=0][fill={rgb, 255:red, 155; green, 155; blue, 155 }  ,fill opacity=0.2 ] (526.41,313.34) -- (488.67,364.41) .. controls (483.04,372.02) and (423.68,337.7) .. (356.1,287.75) .. controls (288.52,237.8) and (238.29,191.12) .. (243.93,183.51) -- (281.67,132.44) .. controls (287.3,124.82) and (346.65,159.14) .. (414.24,209.1) .. controls (481.82,259.05) and (532.04,305.72) .. (526.41,313.34) .. controls (520.78,320.96) and (461.43,286.64) .. (393.85,236.69) .. controls (326.26,186.73) and (276.04,140.06) .. (281.67,132.44) ;
\draw    (421.88,199.82) -- (197,505) ;
\draw [shift={(423.65,197.41)}, rotate = 126.39] [fill={rgb, 255:red, 0; green, 0; blue, 0 }  ][line width=0.08]  [draw opacity=0] (8.93,-4.29) -- (0,0) -- (8.93,4.29) -- cycle    ;
\draw  [fill={rgb, 255:red, 0; green, 0; blue, 0 }  ,fill opacity=1 ] (195.45,503.87) .. controls (194.83,504.73) and (195.02,505.92) .. (195.87,506.55) .. controls (196.73,507.17) and (197.92,506.98) .. (198.55,506.13) .. controls (199.17,505.27) and (198.98,504.08) .. (198.13,503.45) .. controls (197.27,502.83) and (196.08,503.02) .. (195.45,503.87) -- cycle ;

\draw (140.66,71.5) node [anchor=north west][inner sep=0.75pt]  [font=\footnotesize]  {$t$};
\draw (630.83,410.07) node [anchor=north west][inner sep=0.75pt]  [font=\footnotesize]  {$h$};
\draw (90.75,22.54) node [anchor=north west][inner sep=0.75pt]  [font=\footnotesize]  {$r-\sqrt{r^{2} -s^{2}}$};
\draw (505.18,201.92) node [anchor=north west][inner sep=0.75pt]  [font=\footnotesize]  {$s$};
\draw (552.15,473.11) node [anchor=north west][inner sep=0.75pt]  [font=\normalsize]  {$B^{d}( r)$};
\draw (490.25,355.34) node [anchor=north west][inner sep=0.75pt]  [font=\normalsize]  {$g( H_{s,t})$};
\draw (191.57,217.12) node [anchor=north west][inner sep=0.75pt]  [font=\normalsize]  {$S_{v,h}$};
\draw (284.32,393.65) node [anchor=north west][inner sep=0.75pt]  [font=\small]  {$v\in \partial B^{d}( r)$};
\draw (202.97,504.92) node [anchor=north west][inner sep=0.75pt]  [font=\normalsize]  {$O$};

\end{tikzpicture}
    \caption{An illustration of the proof of Lemma~\ref{lem:place R}.}
    \label{Fig:cylinderinacap}
\end{figure}
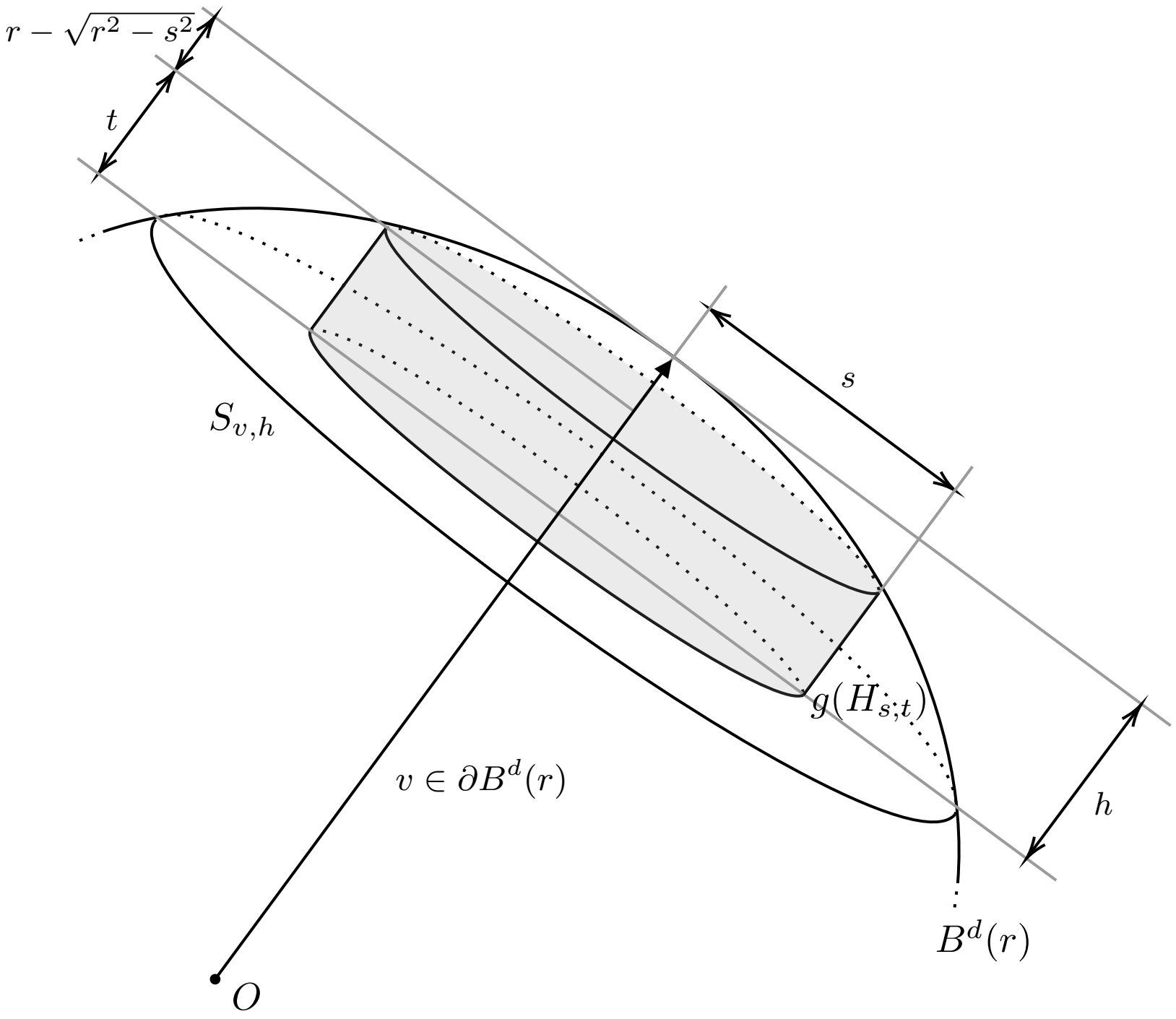

\placeR* \label{lem:place R*}
\begin{proof}
For a direction $v \in \partial B^d(r)$, place a congruent copy $g(H_{s,t})$ of the hypercylinder attached from the inside of $B^d(r)$ so that the axis of $g(H_{s,t})$ points away from the origin along the line spanned by $v$.
The base of $g(H_{s,t})$ that has its boundary on $\partial B^d(r)$ has radius $s$.
By the Pythagorean theorem, the distance from the origin to the center of this base is $\sqrt{r^2 - s^2}$.
Therefore, $g(H_{s,t})$ is contained within the ball slice
\[
S_{v,h} := \left\{ x \in B^d(r) : \left\langle x, v/r \right\rangle \ge r - h \right\},
\]
where the height of the slice is $h = t + r - \sqrt{r^2 - s^2}$. See Figure~\ref{Fig:cylinderinacap}.

Now, we estimate the $(d-1)$-dimensional volume of the spherical cap $C_{v,h} = S_{v, h} \cap \partial B^d(r)$.
The cap is parameterized by polar angles up to $\theta$, where $\cos(\theta) = \frac{r-h}{r} = 1 - \frac{h}{r}$. Using the half-angle identity $1 - \cos(\theta) = 2 \sin^2(\theta/2)$, we get $\sin(\theta/2) = \sqrt{h/2r}$. Since $\varepsilon_0$ is small, $h/r$ is small, guaranteeing $\theta \in (0, \pi/4]$.
Applying the bounds $\frac{2x}{\pi} \le \sin(x) \le x$, we explicitly bound $\theta$ by
\[
2 \sqrt{\frac{h}{2r}} \le \theta \le \pi \sqrt{\frac{h}{2r}}.
\]
The volume of the cap $C_{v,h}$ is given by
\[
\vol_{d-1}(C_{v,h}) = \vol_{d-2}(S^{d-2}) \, r^{d-1} \int_0^\theta \sin^{d-2}(\varphi) \, d\varphi.
\]

Since $\frac{2}{\pi}\varphi \le \sin (\varphi) \le \varphi$ on $[0, \theta]$, the integral evaluates to $\Theta_d(\theta^{d-1})$. Consequently, the cap volume is explicitly bounded by $\Theta_d\left(r^{d-1} (h/r)^{(d-1)/2}\right)$.

For $u \in \partial B^d(r)$ and $\psi>0$, let $C(u,\psi)$ denote the spherical cap centered at $u$ with polar angle $\psi$.
Thus, $C_{v,h}=C(v,\theta)$.
Now, using a standard greedy packing argument, choose a maximal family $\mathcal{S}$ of disjoint spherical caps of polar angle $\theta$.
The angular distance between the centers of any two disjoint caps must be greater than $2\theta$.
By maximality, concentric spherical caps of polar angle $2\theta$ will cover the entirety of $\partial B^d(r)$.
To bound the volume of the expanded caps, we note that for $\theta \le \pi/4$, we have $\sin(2\varphi) = 2\sin(\varphi)\cos(\varphi) \le 2\sin(\varphi)$.
Thus,

$$\int_0^{2\theta} \sin^{d-2}(\varphi) \, d\varphi = 2 \int_0^\theta \sin^{d-2}(2u) \, du \le 2^{d-1} \int_0^\theta \sin^{d-2}(u) \, du.$$

This guarantees $\vol_{d-1}(C(v,2\theta)) \le 2^{d-1} \vol_{d-1}(C(v,\theta))$.
We can now estimate the number of disjoint caps $N = \vert{}\mathcal{S}\vert{}$ from below by
\[
N \ge \frac{\vol_{d-1}(\partial B^d(r))}{\vol_{d-1}(C(v, 2\theta))} \ge \frac{\vol_{d-1}(\partial B^d(r))}{2^{d-1} \vol_{d-1}(C(v, \theta))} \in \Omega_d\left( \left(\frac{r}{h}\right)^{\frac{d-1}{2}} \right).\]

Finally, by placing a hypercylinder $g_i(H_{s,t})$ within each disjoint slice $S_{v_i,h}$, any point $x_i$ chosen from $g_i(H_{s,t})$ satisfies $\langle x_i, v_i/r \rangle \ge r - h$.
If a point $x \in S_{v_j,h}$ with $j\neq i$ satisfied $\langle x,v_i/r\rangle\ge r-h$, then its radial projection $rx/\|x\|_2$ would lie in both $C_{v_i,h}$ and $C_{v_j,h}$, contradicting the disjointness of the caps.
Thus, $\langle x,v_i/r\rangle<r-h$ for every $x\in S_{v_j,h}$ with $j\neq i$, and point $x_i$ is strictly closer to the boundary in direction $v_i$ than any point in the remaining slices.
Therefore, every chosen point $x_i$ can be isolated by a strict separating hyperplane, proving the chosen set of points is in strictly convex position.
\end{proof}

\annulus* \label{lem:annulus*}
\begin{proof}
For fixed $p \in P$ and $j \in \mathbb{Z}_{\geq 0}$, we define $S_p^j = \{x\in\mathbb{R}^d\colon j<d(p,x)\leq j+1\}$.
Then, by definition, we obtain $|N_j^d (p)|=|P \cap S_p^j|$.
Since the minimum distance between two points from $P$ is $1$, the balls
$B^d (q, 1/2)$ have pairwise disjoint interiors for all $q \in P \cap S_p^j$.
For $j=0$, every such ball is contained in $B^d(p,3/2)$, and thus $|N_0^d(p)|=O_d(1)$.
For $j\geq 1$, we have $B^d (q, 1/2) \subset B^d (p, j+ 3/2) \setminus B^d (p, j - 1/2)$ for every $q \in P \cap S_p^j$, and therefore
\[
\bigcup_{q \in P \cap S_p^j }B^d (q, 1/2) \subset B^d (p, j+ 3/2) \setminus B^d (p, j - 1/2).
\]
Taking volumes and using the fact that the interiors of the balls $B^d(q,1/2)$ are pairwise disjoint gives
\[
|N_j^d (p)| \cdot \vol (B^d (1/2)) \leq \vol(B^d (j+3/2)) - \vol(B^d (j-1/2)).
\]

Since $\vol(B^d ( a)) = \vol (B^d ( 1)) \cdot a^d$ for all $a >0$, we obtain 
\[
|N_j^d (p)| \leq 2^d ((j+3/2)^d - (j-1/2)^d) = O_d (j^{d-1}),
\]
for $j\geq 1$. Together with the estimate for $j=0$, this finishes the proof.
\end{proof}

\section{Proof of Theorem~\ref{thm:upperBoundDense}}
\label{sec-appendixC}

\upperBoundDense* \label{thm:upperBoundDense*}

Here, we provide a simple proof of Theorem~\ref{thm:upperBoundDense} (a version of Theorem~\ref{thm:bukhdongtwo} by Bukh and Dong~\cite{Bukh2025}).
We show that, for every integer $d\ge 2$, there is a constant $\beta = \beta(d)>0$ such that for any positive
integer $n$ a random sample of $2n$ points from a $d$-dimensional ball of unit volume contains with positive probability a set $P$ of $n$ points in general position with $\Delta(P)=O_d(n^{\frac{1}{d}})$ containing no subset of $\beta n^{\frac{d-1}{d+1}}$ points in convex position.

The core of the proof is the following result by B\'{a}r\'{a}ny~\cite{barany01}.
Let $K \subseteq \mathbb{R}^d$ be a convex body of volume 1.
We let $p(n,K)$ be the probability that a random sample of $n$ independent, uniform points from $K$ is in convex position.

\begin{theorem}[\cite{barany01}]
\label{thm:Barany}
For every integer $d \geq 2$, there are constants $c_1=c_1(d)>0$, $c_2=c_2(d)>0$, and $n_0(d)$ such that, for every convex body $K \subseteq \mathbb{R}^d$ of unit volume and $n \geq n_0(d)$, 
\[
c_1 \leq n^{\frac{2}{d-1}} \cdot p(n,K)^{1/n} \leq c_2.
\]
\end{theorem}
\begin{proof}[Proof of Theorem~\ref{thm:upperBoundDense}]
Let $B$ be a $d$-dimensional ball of unit volume centered at the origin.
We use $c_d$ to denote the constant such that $\vol_d(B) = c_dr^d$, where $r$ is the radius of $B$.
Note that $r$ and $c_d$ depend only on $d$.
We let $Q$ be a random sample of $2n$ independent, uniform points from $B$.
With probability $1$, the points of $Q$ are in general position.

Since $Q \subseteq B$, the maximum distance between two points from $Q$ is at most $2r$.
Let $\delta=\delta(d) > 0$ be a constant to be determined later, with $\delta\leq r$.
We now estimate the number $X$ of pairs of points from $Q$ that are at distance at most $\delta n^{-1/d}$.
Let $p,q \in Q$ be two distinct points. 
For a fixed point $p$ that is at distance at least $\varepsilon = \delta n^{-1/d}$ from $\partial B$, the probability that $q$ lies at distance at most $\varepsilon$ from $p$ equals the volume of a $d$-dimensional ball of radius $\varepsilon$, that is,
\[
\Pr\left[d(p, q) \leq \delta n^{-1/d} \mid p \text{ is at distance } \geq  \varepsilon \text{ from }\partial B\right] = c_d \varepsilon^d = c_d (\delta n^{-1/d})^d = \frac{c_d \delta^d}{n}.
\]
Since $\vol_d(B) = c_d r^d = 1$, we have $c_d = r^{-d}$, which gives
$\vol_d(B^d(p, \varepsilon)) = \frac{\delta^d}{r^d n}$.
Points lying within distance $\varepsilon$ of the boundary $\partial B$ have a smaller intersection $B^d(p, \varepsilon) \cap B$. 
However, the volume of this boundary layer is
\[
\vol_d(B) - \vol_d(B^d(r-\varepsilon)) = 1 - \left(1 - \frac{\varepsilon}{r}\right)^d \in O_d\left(\frac{d\varepsilon}{r}\right) = O_d(n^{-1/d}).
\]
Integrating over the entire volume $B$, we get
\[
\Pr\left[d(p, q) \leq \delta n^{-1/d}\right] = \frac{c_d \delta^d}{n} \left(1 - O_d(n^{-1/d})\right) \leq \frac{c_d\delta^d}{n}.
\]
The sample $Q$ consists of $2n$ points, yielding $\binom{2n}{2} = n(2n - 1) = 2n^2 - n$ distinct pairs.
By linearity of expectation, we obtain
\[
\mathbb{E}[X] \leq \binom{2n}{2}\frac{c_d\delta^d}{n}<2c_d\delta^d n.
\]
Now, we choose $\delta=\delta(d)>0$ small enough so that $2c_d\delta^d<1/2$.
By Markov's inequality, we then get $\Pr[X \geq n] < 1/2$.
Consequently, with probability more than $1/2$, there are fewer than $n$ pairs of points in $Q$ at distance at most $\delta n^{-1/d}$.
By repeatedly deleting one point from such a pair, we delete fewer than $n$ points and obtain a subset of more than $n$ points in which any two points are at distance greater than $\delta n^{-1/d}$.
We can therefore select a subset $P$ of this set such that $|P|=n$ and any two points of $P$ are at distance greater than $\delta n^{-1/d}$.
Since the maximum distance between two points of $P$ is still at most $2r$, we see that
\[
\Delta(P)<\frac{2r}{\delta n^{-1/d}}=\frac{2r}{\delta}n^{1/d}=O_d(n^{1/d})
\]
with probability greater than $1/2$.

Finally, we show that with probability larger than $1/2$ there are no large subsets of $Q$ that are in convex position.
Since $P \subseteq Q$, the same estimate then holds also for $P$, and the rest of the proof follows from a standard probabilistic argument.

Let $\beta=\beta(d) \geq n_0(d)$ be a constant to be determined later and set $m=\lceil\beta n^{(d-1)/(d+1)}\rceil$.
Let $Y$ be the random variable denoting the number of subsets of size $m$ that are in convex position.
If $m>2n$, then $Y=0$.
Otherwise, by Theorem~\ref{thm:Barany}, we have
\begin{align*}
\mathbb{E}[Y] &= \binom{2n}{m} \cdot p(m,B) 
\leq \left(\frac{2en}{m}\right)^m \cdot c_2^m \cdot m^{\frac{-2m}{d-1}} =\left(\frac{2ec_2n}{m^{(d+1)/(d-1)}}\right)^m \\
&\leq \left(2ec_2\beta^{-\frac{d+1}{d-1}}\right)^m.
\end{align*}
Thus, we can choose $\beta$ large enough so that this expression is less than $1/2$.
By Markov's inequality, we then get $\Pr[Y \geq 1] < 1/2$.

By the union bound,
\[
\Pr[X<n\text{ and }Y=0]\geq1-\Pr[X\geq n]-\Pr[Y\geq1]>0.
\]
Choose a sample $Q$ in this event and in general position, and select $P$ as above.
Then $P$ has $n$ points, satisfies $\Delta(P)=O_d(n^{1/d})$, and contains no subset of $m=\lceil\beta n^{(d-1)/(d+1)}\rceil$ points in convex position, finishing the proof.
\end{proof}

\section{Proof of Theorem~\ref{thm:upperBound}}
\label{sec-appendixD}

\upperBound* \label{thm:upperBound*}
Here, we construct point sets with small spread that give an upper bound on the size of their largest subsets in convex position.
Namely, we prove that, for every integer $d \geq 2$ and a real number $\gamma \in [\frac{1}{d},1)$, there are constants $n_0=n_0(d,\gamma)$, $\alpha = \alpha(d)$, and $\beta = \beta(d,\gamma)$ such that for every $n \geq n_0$ there is a set $P^d_\gamma(n)$ of $n$ points in general position in $\mathbb{R}^d$ satisfying $\Delta(P^d_\gamma(n)) \leq \alpha n^\gamma$ such that no subset of $P^d_\gamma(n)$ in convex position has size larger than $\beta n^{1-\gamma}$.

In the construction of $P^d_\gamma(n)$, we use the following point sets in
$\mathbb{R}^d$, called \emph{$d$-Horton sets}, introduced by
Valtr~\cite{valtr92Horton}, as well as their affine images.
Before we state their definition, we need to introduce some
auxiliary notation.

A point set $P$ in $\mathbb{R}^d$ is in \emph{strongly general
position} if it is in general position and, for every
$k \in [d-1]$, any $k+1$ points of $P$ determine a
$k$-dimensional affine subspace which is not parallel to the
$(d-k)$-dimensional subspace of $\mathbb{R}^d$ spanned by the
last $d-k$ coordinate axes of $\mathbb{R}^d$.
A point $p=(p_1,\dots,p_d) \in \mathbb{R}^d$ lies
\emph{below} a hyperplane $H$ if the point
$(p_1,\dots,p_d+c)$ lies on $H$ for a unique $c>0$.
Similarly, $p$ lies \emph{above} $H$ if
$(p_1,\dots,p_d+c)$ lies on $H$ for a unique $c<0$.
For two finite sets of points $A$ and $B$ in strongly general
position in $\mathbb{R}^d$, we say that $A$ lies
\emph{deep below} $B$ and that $B$ lies \emph{high above} $A$
if there are two sets $A' \supseteq A$ and $B' \supseteq B$
in strongly general position, each of size at least $d$, such
that any point of $A'$ lies below any hyperplane determined by
$d$ points of $B'$ and any point of $B'$ lies above any
hyperplane determined by $d$ points of $A'$.

For an integer $m \geq 2$, let $p_m$ be the $(m-1)$st prime
number. That is, $p_2=2$, $p_3=3$, and so on.
Let $H=\{h_0,\dots,h_{k-1}\}$ be a set of $k$ points in
$\mathbb{R}^d$ in strongly general position, ordered according
to their increasing first coordinate. Note that the strong
general position assumption implies that the first coordinates
of points from $H$ are pairwise distinct.
We define $p_d$ sets $H_z$ for $z=0,\dots,p_d-1$ that
partition $H$ by
\[
H_z
=
\{h_i\in H\colon i\equiv z\;(\bmod\;p_d)\}.
\]

Now, we are ready to state the definition of $d$-Horton sets
that are used in the proof.
For a positive integer $d$, a finite set $H$ of points from
$\mathbb{R}^d$ in strongly general position is a
\emph{$d$-Horton set} if either $d=1$ or $|H|\leq1$, or if
$H$ satisfies the following three recursive conditions:
\begin{enumerate}[(a)]
    \item $\pi(H)$ is a $(d-1)$-Horton set, where
    $\pi(x_1,\dots,x_d)=(x_1,\dots,x_{d-1})$;

    \item for every $z\in\{0,\dots,p_d-1\}$, the set $H_z$ is
    $d$-Horton;

    \item any index set $I\subseteq\{0,\dots,p_d-1\}$ with
    $|I|\geq2$ can be partitioned into non-empty sets $J$ and
    $I\setminus J$ so that
    $\bigcup_{z\in J}H_z$
    lies deep below
    $\bigcup_{z\in I\setminus J}H_z.$
\end{enumerate}

Valtr~\cite{valtr92Horton} gave a recursive construction of
$d$-Horton sets of arbitrary size, showing that for every
$(d-1)$-Horton set $H$, there is a $d$-Horton set $H'$
satisfying $\pi(H')=H$.
We now sketch the construction.
If $H\subseteq\mathbb{R}^{d-1}$ satisfies $|H|\leq1$, then the
statement holds.
An arithmetic-progression subsequence of an $e$-Horton set whose step is coprime to $p_2,\dots,p_e$ is again $e$-Horton. This follows by induction on the dimension and cardinality: the subsequence permutes the residue classes modulo $p_e$, within each class it has the same step, and the projection and separation conditions are inherited. Applying this with $e=d-1$ and step $p_d$ shows that the sets $H_z$ below are $(d-1)$-Horton.
Assume now that $H$ is a larger $(d-1)$-Horton set and that
the statement is true for the relevant $(d-1)$-Horton subsets
$H_z$, where $z=0,\dots,p_d-1$.
Then there are corresponding $d$-Horton sets $H'_z$ for every
$z=0,\dots,p_d-1$.
We shift the sets $H'_z$ one by one in the direction of the
last axis so that every $H'_z$ is high above
$\bigcup_{i=0}^{z-1}H'_i$, where the sets $H'_i$ are already
considered shifted.

The construction can be started in dimension one with a set
whose first coordinates are $1,\dots,m$, and the recursive
lifting does not alter these first coordinates.
Thus, for every $m$, there is a $d$-Horton set
$G=\{g_1,\dots,g_m\}$ such that the first coordinate of $g_i$
is $i$.
Given a point
$q=(q_1,\dots,q_{d-1})\in\mathbb{R}^{d-1}$ and
$\varepsilon>0$, consider the affine transformation
\[
T_{\varepsilon,q}(x_1,\dots,x_d)
=
(q_1+\varepsilon x_2,\dots,q_{d-1}+\varepsilon x_d,x_1).
\]
For sufficiently small $\varepsilon$, every point
$T_{\varepsilon,q}(g_i)$ lies in an arbitrarily small
neighborhood of $(q_1,\dots,q_{d-1},i)$.
Since $T_{\varepsilon,q}$ is non-singular, it preserves convex
position. Consequently, an affine image of a $d$-Horton set
can be placed arbitrarily close to any prescribed vertical
column of grid points.

In our construction, we also use the fact that all subsets in
convex position contained in a $d$-Horton set of size $n$ have
only polylogarithmic size in $n$.
This was shown by K\'{a}rolyi and Valtr~\cite{karolyi2003point}.

\begin{theorem}[\cite{karolyi2003point}]
\label{thm:dHortonSets}
For every integer $d\geq2$, every $d$-Horton set of
cardinality $n\geq2$ contains at most
$c_d(\log n)^{d-1}$ points in convex position, where the constant $c_d>0$ depends
only on $d$.
\end{theorem}

Given a set $P$ of points from $\mathbb{R}^{d-1}$ and a
positive integer $m$, the \emph{$m$-lift of $P$} is the set
\[
\{(p_1,\dots,p_{d-1},i)
  \colon
  (p_1,\dots,p_{d-1})\in P
  \text{ and }i\in[m]\}.
\]
We use $\pi(x_1,\dots,x_d)=(x_1,\dots,x_{d-1})$ to denote the projection from $\mathbb{R}^d$ to
$\mathbb{R}^{d-1}$.
Note that if $Q$ is an $m$-lift of $P$, then $\pi(Q)=P$.

We will also use the following simple observation about
perturbations of lifted point sets.

\begin{lemma}
\label{lem-liftedSets}
Let $R\subseteq\mathbb{R}^{d-1}$ be a finite point set, let
$m$ be a positive integer, and let
\[
L
=
\{(q,i)\colon q\in R,\ i\in[m]\}
\]
be the $m$-lift of $R$.
Then, there is a number $\eta>0$ with the following property.
Suppose that $L'$ is obtained from $L$ by moving every point
by distance less than $\eta$, and let $A'\subseteq L'$ be in
convex position.
Let $A\subseteq L$ be the subset corresponding to $A'$.
If $q$ lies in the interior of the convex hull of $\pi(A)$,
then $A$ contains at most two points of the vertical column
$\{q\}\times[m]$.
\end{lemma}
\begin{proof}
Suppose that $A$ contains three points
$x_1=(q,t_1)$, $x_2=(q,t_2)$, and $x_3=(q,t_3)$, where $t_1<t_2<t_3$.
Let $B$ be the set of points of $A$ that do not belong to the
column over $q$.
Since $q$ is in the interior of the convex hull of $\pi(A)$,
we have $q\in\operatorname{conv}(\pi(B))$; otherwise, $q$
would be a vertex of
$\operatorname{conv}(\pi(B)\cup\{q\})=\operatorname{conv}(\pi(A))$.
Thus adding $q$ to $\pi(B)$ does not change its convex hull,
and $q$ lies in the interior of
$\operatorname{conv}(\pi(B))$.
Consequently, there are positive coefficients
$(\lambda_b)_{b\in B}$ such that
$\sum_{b\in B}\lambda_b=1$ and $\sum_{b\in B}\lambda_b\pi(b)=q$.
Moreover, the points in $\pi(B)$ affinely span~$\mathbb{R}^{d-1}$.
Write $\sum_{b\in B}\lambda_b b=(q,t)$.

If $t<t_2$, then $x_2$ is a strict convex combination of
$(q,t)$ and $x_3$.
After substituting the positive convex combination defining
$(q,t)$, we obtain a positive convex representation of $x_2$
using points of $B\cup\{x_3\}$.
These points affinely span $\mathbb{R}^d$. 
Indeed, if $B$
itself does not affinely span $\mathbb{R}^d$, then
the affine hull of $B$ is a $(d-1)$-dimensional affine
subspace whose projection onto $\mathbb{R}^{d-1}$ is
surjective. 
Hence it is the graph of an affine function
$f\colon\mathbb{R}^{d-1}\to\mathbb{R}$. 
Since
$(q,t)$ lies in the affine hull of $B$, we have $f(q)=t$, whereas
$x_3=(q,t_3)$ is not in the affine hull of $B$ because $t_3\neq t$.
It follows that $B\cup\{x_3\}$ affinely spans
$\mathbb{R}^d$.
Hence $x_2$ lies
in the interior of their convex hull.
The case $t>t_2$ is analogous, using $x_1$ instead of $x_3$.

Finally, suppose that $t=t_2$.
If $B$ affinely spans $\mathbb{R}^d$, then the displayed
positive convex representation already shows that $x_2$ lies
in the interior of $\operatorname{conv}(B)$.
Otherwise, $B$ spans a $(d-1)$-dimensional affine subspace.
Choose positive numbers $\mu$ and $\nu$ such that
$\mu(t_1-t_2)+\nu(t_3-t_2)=0$ and $\mu+\nu<1$.
Then
\[
x_2
=
\mu x_1+\nu x_3
+
(1-\mu-\nu)\sum_{b\in B}\lambda_b b
\]
is a positive convex representation by a set that affinely
spans $\mathbb{R}^d$.
Thus, also in this case, $x_2$ lies in the interior of the convex hull of $A\setminus\{x_2\}$.

This strict containment is preserved by every sufficiently
small perturbation.
Since $L$ has only finitely many subsets and choices of the
three points in a column, a single
number $\eta>0$ can be chosen for all of them.
It follows that $A'$ cannot be in convex position if it
contains three points corresponding to a column over an
interior point $q$.
\end{proof}

We now introduce the construction of the point set
$P^d_\gamma(n)$ for given positive integers $d$ and $n$ and a
real number $\gamma\in[\frac1d,1)$.
We proceed inductively on $d$.
For $d=1$, we define $P^1_1(n)=[n]$ for every $n\in\mathbb{N}$.

Now assume that $d\geq2$.
Set $N=\lceil n^{1-\gamma}\rceil$ and $M=\lceil n^\gamma\rceil$.
Consider the set
$P=P^{d-1}_{\frac1{d-1}}(N)$, and let $Q$ be the $M$-lift of $P$.
Note that
$|Q|=NM\geq n$.

Let $\delta_d>0$ be a sufficiently small real number to be
determined later.
We obtain a set $Q'$ from $Q$ by perturbing the points of $Q$
as follows.
For every
$q=(q_1,\dots,q_{d-1})\in P$, the $M$ points of the column
over $q$ are replaced by a set $H(q)=\{h^q_1,\dots,h^q_M\}$ which is an affine image of a $d$-Horton set and such that
$h^q_i$ lies in the $\delta_d$-neighborhood of $(q_1,\dots,q_{d-1},i)$ for every $i\in[M]$.
The affine images can be chosen generically so that $Q'$ is in
general position.

For every $q\in P$, define $C_q=\pi(H(q))$.
Then $C_q$ is contained in the ball
$B^{d-1}(q,\delta_d)$.
The number $\delta_d$ is chosen small enough to ensure that the
family $(C_q)_{q\in P}$ is pairwise disjoint and that every
transversal of $(C_q)_{q\in P}$ has the same order type as
$P$. We also require $\delta_d<\eta$, where $\eta$ is supplied by Lemma~\ref{lem-liftedSets} for the $M$-lift $Q$ of $P$.
All these conditions can be satisfied simultaneously, since
the $d$-Horton sets can be placed arbitrarily close to their
corresponding columns.

Finally, we define $P^d_\gamma(n)$ as an arbitrary subset of
$Q'$ of size $n$.
This is possible since $|Q'|=|Q|\geq n$.

Next, we prove Theorem~\ref{thm:upperBound} by showing that
$P^d_\gamma(n)$ does not have too large spread and does not
contain large subsets in convex position.

\begin{proof}[Proof of Theorem~\ref{thm:upperBound}]
Let $d\geq2$ be an integer, let
$\gamma\in[\frac1d,1)$ be a real number, and let $n$ be
sufficiently large with respect to $d$ and $\gamma$.

First, we prove by induction on $d$ that, for every
$\delta>0$, we can choose the numbers
$\delta_2,\dots,\delta_d$ small enough so that each point of
$P^d_\gamma(n)$ lies in the $\delta$-neighborhood of a point
from $[M]^d$, where $M=\lceil n^\gamma\rceil$, and distinct points of $P^d_\gamma(n)$ correspond to distinct grid points.

This statement is trivial for $d=1$, so assume that $d\geq2$.
Let $Q$ be the set from the construction such that
$P^d_\gamma(n)$ is a subset of the perturbation $Q'$ of $Q$.
Then $P=\pi(Q)
=
P^{d-1}_{\frac1{d-1}}(N)$ for $N=\lceil n^{1-\gamma}\rceil$.
By the induction hypothesis, for every $\delta'>0$, there is a
choice of $\delta_2,\dots,\delta_{d-1}$ such that each point of
$P$ lies in the $\delta'$-neighborhood of a distinct point
from $[\lceil N^{1/(d-1)}\rceil]^{d-1}$.
Since $\gamma\geq1/d$, we have $\gamma(d-1)\geq1-\gamma$.
Consequently, $M^{d-1}
\geq n^{\gamma(d-1)}
\geq n^{1-\gamma}$.
Since $M^{d-1}$ is an integer, it follows that $N=\lceil n^{1-\gamma}\rceil\leq M^{d-1}$,
and therefore $\lceil N^{1/(d-1)}\rceil\leq M$.
Thus $
[\lceil N^{1/(d-1)}\rceil]^{d-1}
\subseteq [M]^{d-1}$.
Since $Q$ is an $M$-lift of $P$, we can choose $\delta'$ and
$\delta_d$ small enough so that all points of $Q'$ lie in the
$\delta$-neighborhoods of distinct points from $[M]^d$.
Since $P^d_\gamma(n)\subseteq Q'$, we obtain the desired claim.

We now bound the spread of $P^d_\gamma(n)$.
By the claim, we can choose the numbers
$\delta_2,\dots,\delta_d$ small enough so that each point of
$P^d_\gamma(n)$ lies in the $\delta$-neighborhood of a
distinct point from $[M]^d$, where
$\delta<1/4$.
Since the minimum distance between two distinct points of
$[M]^d$ is $1$, the minimum distance between two points from
$P^d_\gamma(n)$ is at least $1-2\delta>\frac{1}{2}$.
The maximum distance between two points from $[M]^d$ is at
most $\sqrt{d}(M-1)$.
It follows that the maximum distance between two points of
$P^d_\gamma(n)$ is at most
$\sqrt{d}(M-1)+2\delta
\leq \sqrt{d}M+\frac{1}{2}$.
Since $M=\lceil n^\gamma\rceil\leq2n^\gamma$,
we obtain
\[
\Delta(P^d_\gamma(n))
\leq
\frac{2\sqrt{d}\,n^\gamma+\frac{1}{2}}{1/2}
\leq
(4\sqrt{d}+1)n^\gamma.
\]
Thus we may take, for example,
$\alpha(d)=4\sqrt{d}+1$.

It remains to estimate the size of the largest subset of
$P^d_\gamma(n)$ in convex position.
We proceed by induction on $d$.
If $d=1$, then the statement is trivial, as there are at most
two points of $P^1_1(n)$ in convex position.

Now assume that $d\geq2$.
Since $P^d_\gamma(n)\subseteq Q'$, it suffices to show that
$Q'$ does not contain a subset in convex position of size
larger than $\beta n^{1-\gamma}$ for some constant
$\beta=\beta(d,\gamma)>0$.

Let $A'$ be a subset of $Q'$ in convex position.
For every point $a'\in A'$, let $a$ be the corresponding point
of $Q$ before the perturbation, and let $A=\{a\in Q\colon a'\in A'\}$.
In particular, $|A'|=|A|$.

Consider the set $\pi(A)\subseteq\mathbb{R}^{d-1}$.
Let $V$ be the set of points of $\pi(A)$ that lie on the
boundary of $\operatorname{conv}(\pi(A))$, and let $I=\pi(A)\setminus V$.
Thus, every point of $I$ lies in the interior of
$\operatorname{conv}(\pi(A))$.

The set $P=\pi(Q) = P^{d-1}_{\frac1{d-1}}(N)$, where
$N=\lceil n^{1-\gamma}\rceil$, is in general position.
Consequently, every point of $V$ is a vertex of
$\operatorname{conv}(\pi(A))$, and hence $V$ is in convex
position.
By the induction hypothesis, there is a constant
$\beta'=\beta'(d)>0$ such that
$|V| \leq \beta' N^{\frac{d-2}{d-1}}$.
Since $N\leq2n^{1-\gamma}$, after increasing $\beta'$ if
necessary, we obtain
\[
|V|
\leq
\beta'
n^{(1-\gamma)\frac{d-2}{d-1}}.
\]

For every point $v\in V$, let $V'_v$ be the set of points
$a'\in A'$ whose corresponding point $a\in A$ satisfies
$\pi(a)=v$.
Since $A'$ is in convex position, the points in $V'_v$ are in
convex position.
By the construction, they form a subset of an affine image of
a $d$-Horton set of size $M$.
It follows from Theorem~\ref{thm:dHortonSets} that
\[
|V'_v|
\leq
c_d(\log M)^{d-1}.
\]

For every point $q\in I$, let $I'_q$ be the set of points
$a'\in A'$ whose corresponding point $a\in A$ satisfies
$\pi(a)=q$.
By Lemma~\ref{lem-liftedSets} and the choice of
$\delta_d$, we have
\[
|I'_q|\leq2.
\]
Moreover,
\[
|I|
\leq |P|
=
N
=
\lceil n^{1-\gamma}\rceil
\leq2n^{1-\gamma}.
\]

Altogether, we have
\begin{align*}
|A'|
&\leq
\sum_{v\in V}|V'_v|
+
\sum_{q\in I}|I'_q|\\
&\leq
|V|\cdot c_d(\log M)^{d-1}
+
2|I|\\
&\leq
\beta' c_d
n^{(1-\gamma)\frac{d-2}{d-1}}
(\log M)^{d-1}
+
4n^{1-\gamma}.
\end{align*}
Since $M\leq2n^\gamma$, we have $\log M=O(\log n)$ and it follows that, for $n$ sufficiently large with respect to $d$ and $\gamma$,
\[
|A'|
\leq
\beta n^{1-\gamma}
\]
for a sufficiently large constant
$\beta=\beta(d,\gamma)>0$.
This completes the proof.
\end{proof}

\section{Proof of Theorem \ref{thm:hardness}}
\label{sec-appendixE}

In this section, we prove the following result, resolving Problem~\ref{prob:complexity} posed by Dumitrescu and T\'oth~\cite{DumiToth2022}.

\hardness* \label{thm:hardness*}

We use the following two lemmas, the proofs of which we provide later.
The first ingredient is a hardness result for the problem of finding independent sets of a given size on penny graphs of a certain type. For this, we strengthen a result of Cerioli, Faria, Ferreira, and Protti~\cite{Cerioli2011}.
We then provide a reduction from this problem, similarly as in~\cite{giannopoulos}.
Recall that a \emph{penny graph} is a graph in which vertices are represented by unit circles bounding disks with pairwise disjoint interiors such that there is an edge if and only if the circles representing its endvertices are tangent.

\begin{restatable}[\restateref{lem:penny}]{lemma}{penny}
\label{lem:penny}
	It is NP-hard to decide whether a given penny graph $G=(V,E)$ has an independent set of size at least $k$, even when supplied with a rational planar straight-line drawing $(x_v)_{v\in V}$ satisfying the following. Writing $m=|V|$, $e=|E|$, and $m_{uv}=(x_u+x_v)/2$ for $uv\in E$, we require:
	\begin{enumerate}
		\item The points $x_v$ and $m_{uv}$ are pairwise at distance at least $2$.
		\item For every $uv\in E$,
		\[
		2\leq |x_u-x_v|\leq 10,\qquad
		|x_w-m_{uv}|^2\geq \frac{|x_u-x_v|^2}{4}+1
		\quad\forall w\in V\setminus\{u,v\}.
		\]
		\item $x_v\in[0,b]^2$ for all $v\in V$, where $b\geq m+e+100$ is an integer polynomially bounded in the size of the original instance.
	\end{enumerate}
\end{restatable}

Our second ingredient in the proof of Theorem \ref{thm:hardness} is a construction of Bukh and Dong
\cite{Bukh2025}, which we restate for $d=3$, and prove that we can embed it using coordinates of polynomial length.

\begin{restatable}[\restateref{lem:bd-construction}]{lemma}{bdConstruction}
\label{lem:bd-construction}
	There exists an absolute integer constant $C\geq 1$ such that, for every power of two $R\geq 2$, a rational point set $Q_R\subset\mathbb{R}^3$ of $R^3$ points in general position can be constructed in time polynomial in $R^3$ with the following properties:
	\begin{enumerate}
		\item There is a bijection $f:\{0,\ldots,R-1\}^3\to Q_R$ such that
      $\|f(g)-g\|_2\le 1/100$ for every $g \in \{0,\ldots,R-1\}^3$.
		\item Every subset of $Q_R$ in convex position has size at most $CR^{3/2}$.
		\item The coordinates of $Q_R$ have polynomial encoding length.
	\end{enumerate}
\end{restatable}

\medskip

We now proceed with the proof of Theorem~\ref{thm:hardness}. 

\begin{proof}[Proof of Theorem~\ref{thm:hardness}]
For a finite point set $P\subset\mathbb{R}^3$, let $g(P)$ denote the maximum cardinality of a subset of $P$ in convex position. For a graph $H$, let $\alpha(H)$ denote its independence number.
Let $G=(V,E)$ be a penny graph from Lemma~\ref{lem:penny}.
Let $m=|V|$, $e=|E|$, and let $b$ be the integer coordinate bound supplied by Lemma~\ref{lem:penny}, so that $b\geq m+e+100$. Let $C$ be the absolute integer constant from Lemma~\ref{lem:bd-construction}.
We set $s=64(C+1)^2b^3$, $t=s^2$,
and let $R$ be the smallest power of two satisfying $R\geq bs$.
Note that $bs\leq R<2bs$ and $CR^{3/2}+4<t$.

First, we take $t=s^2$ translated copies of the planar representation of $G$. For each pair of integers
$0\leq i,j<s$, we translate the representation by $(4bi-2bs,\;4bj-2bs)$. Let $G^{(t)}$ be the disjoint union of these copies.

All vertices and edge midpoints lie in $[-2R,2R]^2$. Points belonging to different copies are at distance at least $3b$. Consequently, the separation and inequalities in Lemma~\ref{lem:penny} also hold between points belonging to different copies. In particular, for every edge $uv$ of $G^{(t)}$ and every vertex $w\notin\{u,v\}$, we have
\begin{equation}\label{eq:hard-gabriel}
	\|x_w-m_{uv}\|^2-\frac{\|x_u-x_v\|^2}{4}\geq1.
\end{equation}

For each $(\sigma,\tau)\in\{-1,1\}^2$, we define the \emph{anchor set}
\[
D_{\sigma,\tau}
=
\bigl\{(\sigma(8R+2i),\tau(8R+2j)):i,j\in\mathbb Z,\;0\leq i,j<R\bigr\}.
\]
We have four anchor sets in total, and each has cardinality $R^2$. Its points have both coordinate
absolute values in $[8R,10R)$, and distinct points in the same anchor set
are at distance at least $2$.

We set $c=\frac{1}{100R}$, $\eta=\frac{c}{1000R}$, and $L(x)=(x_1,x_2,c\|x\|^2)$ for $x=(x_1,x_2)\in\mathbb{R}^2$. In particular, $L(x)$ is a \emph{lifting} of the point $x$ onto an elliptic paraboloid in $\mathbb{R}^3$.

We are now ready to construct our set of \emph{hard points} $H$. It consists of the following:
\begin{itemize}
	\item the \emph{vertex points} $p_v=L(x_v)$ for all vertices $v$ of $G^{(t)}$,
	\item the \emph{anchor points} $L(a)$ for all $a\in D_{\sigma,\tau}$ and all
	$(\sigma,\tau)\in\{-1,1\}^2$,
	\item the \emph{blocker}
	$b_{uv}=\frac{p_u+p_v}{2}+\eta(0,0,1)$ for every edge $uv$ of $G^{(t)}$.
\end{itemize}

Let $A$ be the set of all anchor points, $B$ be the set of all blockers,
and let $H$ be the union of the anchors, blockers, and vertex points.
Then
\begin{equation}\label{eq:hard-size}
	|H|=4R^2+t(m+e)\leq5R^2,
\end{equation}
where the inequality follows $R^2\geq b^2t$ and $t(m+e)\leq R^2/b\leq R^2$.

We next establish two geometric properties of these hard points.

\begin{claim}\label{cl:hard-yes}
	For every independent set $I$ of $G^{(t)}$, the point set $A\cup B\cup\{p_v:v\in I\} $ is in convex position. Moreover, all these convexity statements are
	preserved by a sufficiently small simultaneous perturbation of the hard
	points.
\end{claim}
\begin{claimproof}[Proof of Claim~\ref{cl:hard-yes}]
	Every lifted point $L(x)$ is strictly exposed from below by the tangent
	plane to the paraboloid at $x$. Every blocker lies strictly above this plane, since
	it lies strictly above the paraboloid at its projection.
	
	Fix an edge $uv$. The plane
	\[
	h_{uv}(y)=c\big(2m_{uv}\cdot y-\|m_{uv}\|^2+\frac{\|x_u-x_v\|^2}{4}\big)
	\]
	passes through $p_u,p_v$. By~\eqref{eq:hard-gabriel}, every other vertex
	point lies at least $c$ above it; the same is true, with margin at least
	$c/2$, for every other blocker, since at least one endpoint of its edge has margin $c$. Anchors lie above it as well, with margin at least $c(72R^2-25)>c/2$ since their projections differ from $m_{uv}$ by at least $6R$ in each coordinate.
	
	Suppose $u\notin I$, and put $w=x_v-x_u$. We tilt this plane to
	\[
	z=h_{uv}(y)+\eta-\frac{4\eta}{\|w\|^2}w\cdot(y-m_{uv}).
	\]
	It passes through $b_{uv}$, lies strictly below $p_v$, and has $p_u$
	strictly below it. All other hard points remain strictly above it. 
    Indeed, since $\|w\|\geq2$ and all relevant projections are within
	$20R$ of $m_{uv}$, the tilt changes the height by at most
	\[
	\eta+\frac{4\eta}{\|w\|}\,20R
	\leq41\eta R<c/2.
	\]
	Thus $b_{uv}$ is exposed whenever $u\notin I$. The symmetric tilt works
	when $v\notin I$. Since $I$ is independent, every selected blocker is
	therefore exposed.
	
	Together with the tangent planes exposing all selected lifted vertices
	and anchors, this proves that the selected set is in convex position.
	Finally, all inequalities used are strict and finite in number, so they
	remain valid under a sufficiently small simultaneous perturbation.
\end{claimproof}

\begin{claim}\label{cl:hard-contain}
	Choose one anchor point from each of the four anchor sets $D_{\sigma,\tau}$. For every edge
	$uv$ of~$G^{(t)}$, the blocker $b_{uv}$ lies strictly inside the convex
	hull of the two points $p_u,p_v$ and the four chosen anchors. These
	containments are all preserved by a sufficiently small simultaneous
	perturbation.
\end{claim}
\begin{claimproof}[Proof of Claim~\ref{cl:hard-contain}]
	The convex hull of the four chosen anchor projections contains the square
	$[-8R,8R]^2$. Indeed, for every direction $w\in\mathbb{R}^2$, one of the
	four chosen anchors has signs agreeing with those of $w$, and its scalar
	product with $w$ is at least $8R(|w_1|+|w_2|)$. Hence the edge midpoint projection
	$q=(x_u+x_v)/2\in[-2R,2R]^2$ lies in its interior. Thus
	$q$ is a convex combination, with strictly positive weights
	$\lambda_{\sigma,\tau}$, of the four anchor projections.
	
	Let $a^*=(q,z^*)$ be the corresponding convex combination of the
	lifted anchors. Since each anchor projection has squared norm at least $128R^2$, $z^*\geq128cR^2=1.28R$. 
	On the other hand, writing
	$p^*=\frac{p_u+p_v}{2}=(q,z_0)$,
	we have $z_0\leq8cR^2=0.08R$.
	
	Since
	$b_{uv}=(q,z_0+\eta)$, it follows that
	$
	b_{uv}=(1-\theta)p^*+\theta a^*$ and 
	$\theta=\frac{\eta}{z^*-z_0}\in(0,1)$.
	As $p^*=(p_u+p_v)/2$ and all $\lambda_{\sigma,\tau}>0$,
	this expresses $b_{uv}$ as a convex combination with strictly
	positive coefficients of the six specified points.
	These points affinely span $\mathbb R^3$, as their projections span
	$\mathbb R^2$, while $a^*-p^*$ is a nonzero vertical vector parallel to their
	affine hull. Hence the positive convex combination places $b_{uv}$
	strictly inside their convex hull.
	
	There are only polynomially many such containments, since there are $t e$ blockers and $R^8$ choices of four anchors. Each containment is strict, so all of them persist under a sufficiently small simultaneous perturbation.
\end{claimproof}

The hard points alone do not yet give the desired control over the size of arbitrary convex subsets. We therefore introduce a filler, made up of the construction from Lemma~\ref{lem:bd-construction}, to ensure that the points outside the hard construction contribute only a bounded additive term to any such subset.

We take the point set $Q_R$ from Lemma~\ref{lem:bd-construction}, scale it by $4$, and translate it by $(0,0,10R)$. 
We retain any
$R^3-|H|-4$ of its points, and call the resulting set $F$. This number is positive
by~\eqref{eq:hard-size}. The minimum pairwise distance in $F$ is greater
than $3.9$, and, by Lemma~\ref{lem:bd-construction} and heredity of convex position, $g(F)\leq CR^{3/2}$.

We add the four points $T=\{(-50R,0,0),(50R,0,0),(0,0,20R),(0,1,20R)\}$.
The first two points are at distance $100R$, and the last two are at
distance $1$. The four points are affinely independent.

Let $P_0=H\cup F\cup T$. By construction, we have $n=|P_0|=R^3$. Every point of
$P_0$ other than the first two points in $T$ has
Euclidean norm less than $22R$. Thus every pairwise distance other than
the distance between those first two points is strictly less than $100R$.
Moreover, every pairwise distance other than the distance between the
last two points in $T$ is strictly greater than
$1$. For pairs within $H$, this follows from the separation conditions
in Lemma~\ref{lem:penny} for vertex and edge-midpoint projections, and from the spacing and coordinate ranges of the anchors. For pairs involving $F$ or $T$, it follows
from their coordinate ranges and the separation estimates above.

\medskip

We now perturb all points outside $T$ by sufficiently small rational
amounts so that:
\begin{enumerate}
	\item all exposing inequalities in Claim~\ref{cl:hard-yes} remain
	valid,
	\item all strict containments in Claim~\ref{cl:hard-contain} remain
	valid,
	\item every orientation of four points of $F$ retains its sign,
	\item every distance other than the fixed unit distance remains
	greater than $1$, and every distance other than the fixed diameter
	remains less than $100R$,
	\item the resulting point set is in general position.
\end{enumerate}
We denote the resulting point set by $P$, keeping the same names for its
subsets.

\medskip

For completeness, all perturbations can be performed deterministically
with polynomially many bits. Before perturbation, all coordinates are
rational of polynomial encoding length, and every required exposing,
orientation, distance, and containment condition has positive rational
slack. Here distances are compared after squaring, and exposing inequalities use the fixed rational normals. For the containments in Claim~\ref{cl:hard-contain}, such a
slack can be obtained from the facet planes of the corresponding
six-point hulls. For facet inequalities $a_j\cdot x\le d_j$, the hull contains the ball about $b_{uv}$ of radius $r=\min_j(d_j-a_j\cdot b_{uv})/\|a_j\|_1$. Moving the blocker and the six vertices by at most $\rho$ costs at most $2\rho$ in each unit support direction, so $2\rho<r$ suffices. For each remaining test $f$, its bounded degree and arity give a polynomial-bit bound $M$ on the sum of its absolute first derivatives on the unit box. It suffices to take $\rho<\min\{1,|f|/(2(1+M))\}$ at the initial coordinates. Since there are polynomially many conditions, we can
choose a rational $\rho>0$ of polynomial encoding length small enough
to preserve them all.

To ensure general position, keep the four points of $T$ fixed and
process all remaining points one at a time. For each point $p$, choose
its new position on the rational curve $p+\frac{\rho}{10}(u,u^2,u^3)$, with $0<u<1$.
Avoid the planes determined by triples of previously placed points
and, for each pair of previously placed points, one plane containing
their line. Substituting the curve into the equation of any such plane
gives a nonzero polynomial of degree at most three, so each plane
forbids at most three parameter values. There are $O(n^3)$ such
planes; hence a polynomial-size rational grid contains an admissible
value. The resulting displacement is less than $\rho$, and all
coordinates retain polynomial encoding length.
The four fixed points of $T$ themselves have no three collinear and
are not coplanar. The procedure therefore ensures that no three
points are collinear and no four are coplanar.

The perturbation preserves the order type of $F$, the required
properties of the hard points, and all distance inequalities.
Since $T$ remains fixed, we retain
\[
|P|=R^3,\qquad
\min_{p\ne q\in P}\|p-q\|=1,\qquad
\diam(P)=100R=100|P|^{1/3}.
\]
In particular, $\Delta(P)=100|P|^{1/3}$.

\medskip

We now verify the correctness of the reduction.
Set $K=4R^2+t(e+k)$. We show that $\alpha(G)\ge k$ if and only if $g(P)\ge K$.

If $\alpha(G)\ge k$, choose an independent set of size $k$ in each
copy of $G$. By Claim~\ref{cl:hard-yes}, the corresponding vertex
points, together with all anchors and blockers, form a set in convex position
of size $4R^2+t(e+k)=K$.
Conversely, suppose $\alpha(G)\le k-1$, and let $S\subseteq P$ be
in convex position. By Lemma~\ref{lem:bd-construction}, $|S\cap(F\cup T)|\le CR^{3/2}+4<t$.
If $S$ misses an anchor set, then $|S|<3R^2+t(m+e)+t<K$,
where the last inequality follows from $R^2\ge b^2t>t(m+1)$
and $k\ge1$.
Otherwise, $S$ contains a point from each of the four anchor sets. Choose one point from each anchor set. Claim~\ref{cl:hard-contain} implies that, for every edge $uv$, $S$ cannot contain all of $p_u,p_v,b_{uv}$. In one copy of $G$, let $I$ and $J$ denote the selected vertices and edge blockers, respectively. Writing $e_G(I)$ for the number of edges induced by
$I$, we have
$
|J|\le e-e_G(I)
$
and 
$
|I|-e_G(I)\le\alpha(G)\le k-1$.
Thus $|I|+|J|\le e+k-1$. Summing over the $t$ copies gives
\[
|S|<4R^2+t(e+k-1)+t=K.
\]
This proves the equivalence.

Finally, $R<2bs$ and $s=64(C+1)^2b^3$ imply
$|P|=R^3 \in O(b^{12})$. Since $b$ is polynomially bounded in
the size of the original instance, and the filler construction and final perturbation are
polynomial-time, the reduction has polynomial size and produces
rational coordinates of polynomial encoding length. This finishes the proof of Theorem~\ref{thm:hardness}.
\end{proof}

\subsection{Proofs of the Lemmas~\ref{lem:penny} and~\ref{lem:bd-construction}}

In this subsection, we complete the proof of Theorem~\ref{thm:hardness} by providing the proofs of the two auxiliary lemmas that we used.

\penny* \label{lem:penny*}
\begin{proof}
	We apply a reduction from Vertex Cover on planar graphs of maximum degree at most three, which is NP-complete~\cite{GareyJohnson1977}.
	Let \(G'=(V',E')\) be such an instance, and write \(m'=|V'|\) and \(e'=|E'|\). Let \(k'\) be the prescribed vertex-cover bound. We may assume $0\le k'<m'$, since the remaining cases are trivial.
	
	We use the construction of Cerioli, Faria, Ferreira, and Protti~\cite{Cerioli2011}. They first obtain a planar orthogonal grid embedding of \(G'\), with integer vertex coordinates and polynomially bounded area. Their construction replaces each original vertex by a disk and each embedded edge \(uv\) by a path of \(4\ell_{uv}\) disks, using fixed local displacements. Here $\ell_{uv}$ is the number of unit grid steps on the embedded edge.
	Set \(L=\sum_{uv\in E'}\ell_{uv}\). The resulting penny graph \(G=(V,E)\) has \(m=|V|=m'+4L\). Moreover, they prove that
	\[
	G'\text{ has a vertex cover of size at most }k'
	\Longleftrightarrow
	G\text{ has a vertex cover of size at most }k'+2L.
	\]
	Taking complements, we obtain
	\[
	G'\text{ has a vertex cover of size at most }k'
	\Longleftrightarrow
	\alpha(G)\ge k:=m-(k'+2L)=m'+2L-k'.
	\]
	Thus, Independent Set is NP-hard on the resulting penny graphs.
	
	\medskip
	
	We next construct a rational planar representation satisfying the three additional conditions. We first normalize the penny representation so that every disk has radius one, and let \(c_v\in\mathbb R^2\) be the center of the disk corresponding to \(v\in V\). Then $|c_u-c_v|\ge2$ for $u\neq v\in V$.	
	
	By the construction, every center is an integer grid point, up to a fixed scaling and translation, or belongs to one of finitely many fixed local displacement patterns and their rotations and reflections. To specify the displacements, we take grid spacing $8$ and place centers every $2$ units on the embedded edges. On one grid step of each original edge, in coordinates from $(0,0)$ to $(8,0)$, replace the center $(4,0)$ by $(15/4,\sqrt{15}/4)$ and $(17/4,-\sqrt{15}/4)$ in this order. The five consecutive distances are $2$, and all nonconsecutive distances on this step exceed $2$. Each new center lies within $1$ of the step and at least $15/4$ from each perpendicular grid line, so it creates no contact with a different step. This gives exactly $4\ell_{uv}$ internal centers. Consequently, all coordinates belong to a fixed number field \(K=\mathbb Q(\sqrt{15})\), independent of the input, and are integer translates of a finite collection of fixed algebraic numbers. In particular, their absolute values are polynomially bounded, and they can be approximated to inverse-polynomial precision in polynomial time.
	
	For each edge \(uv\in E\), put \(z_{uv}=(c_u+c_v)/2\). We first note that any two distinct points in $\{c_v:v\in V\}\cup\{z_{uv}:uv\in E\}$
	are at distance at least one. Indeed, distinct centers are at distance at least two, and an endpoint is at distance one from the midpoint of an incident edge. If \(w\notin\{u,v\}\), a rigid motion lets us assume \(c_u=(-1,0)\), \(c_v=(1,0)\), and \(z_{uv}=(0,0)\). Writing \(c_w=(a,b)\), we know that
	$
	(a-1)^2+b^2\ge4$
    and
    $
	(a+1)^2+b^2\ge4
	$,
	and hence $|c_w-z_{uv}|^2=a^2+b^2\ge3$.
	
	Finally, if two edges \(uv\) and \(u'v'\) share an endpoint, say $u=u'$, then their midpoints are at distance \(|c_v-c_{v'}|/2\ge1\). If they are vertex-disjoint, then all four distances between their endpoints are at least \(2\). Hence
	\[
	\begin{aligned}
		4
		&\le \frac14\bigl(
		|c_u-c_{u'}|^2+|c_u-c_{v'}|^2+|c_v-c_{u'}|^2+|c_v-c_{v'}|^2
		\bigr)\\
		&=|z_{uv}-z_{u'v'}|^2
		+\frac{|c_u-c_v|^2}{4}
		+\frac{|c_{u'}-c_{v'}|^2}{4}=|z_{uv}-z_{u'v'}|^2+2.
	\end{aligned}
	\]
	Therefore, $|z_{uv}-z_{u'v'}|\ge\sqrt{2}>1$.
	
	\medskip
	Note that the straight-line drawing joining \(c_u\) to \(c_v\) for every edge \(uv\) is planar.

We now show that this drawing can be approximated by rational points while preserving planarity. Consider all pairs consisting of a vertex and a nonincident edge, or two nonincident edges. Their corresponding geometric objects are disjoint. Let \(\Delta>0\) be the minimum distance between any such pair, taking \(\Delta=1\) if there are no such pairs.
	
	There is a constant $B$, independent of the input, such that $\Delta^2\ge(m'+e'+2)^{-B}$.
	Indeed, every squared distance from a vertex $w$ to an edge $uv$ belongs to \(K\), as the projection parameter onto the supporting line is $\lambda=\frac{(c_w-c_u)\cdot(c_v-c_u)}4\in K$, and, when \(0\le\lambda\le1\), the squared distance is $|c_w-c_u|^2-\frac{((c_w-c_u)\cdot(c_v-c_u))^2}{4}\in K$.
	Otherwise, it is the squared distance to an endpoint. The distance between two disjoint planar segments is the minimum of the endpoint-to-segment distances. Thus \(\Delta^2\) is the minimum of finitely many positive elements of the fixed field \(K\). Since the coordinates are integer translates of fixed algebraic constants and are polynomially bounded, these expressions have fixed algebraic degree and polynomially bounded height. All the relevant comparisons can be carried out exactly in \(K\), so the bound is effective.
	
	We choose $\varepsilon=\min\left\{\frac1{100},
	\frac{(m'+e'+2)^{-B}}{100}\right\}$.
	Then \(2\varepsilon<\Delta\). Approximate each scaled center \(4c_v\) by a rational point \(x_v\in\mathbb Q^2\) with $
	|x_v-4c_v|<\varepsilon$. This can be done in polynomial time by rational interval approximation of the fixed algebraic constants.
	
	Every point on an edge segment moves by less than \(\varepsilon\) under this perturbation, using the same affine parameter on the original and perturbed segments. Hence all nonincident vertex-edge pairs and all pairs of nonincident edges remain disjoint. For incident edges, the original angle is at least \(\pi/3\), and each scaled edge vector has length eight. Since $
	|x_v-4c_v|<\varepsilon$, its perturbation has norm less than \(2\varepsilon\), so its direction changes by less than \(2\varepsilon\). Since the original unit directions are separated by at least one, the perturbed directions remain distinct. Thus the rational points \(x_v\), joined according to \(E\), still form a planar drawing.
	
	\medskip
	
It remains to verify the required inequalities. Put \(m_{uv}=(x_u+x_v)/2\). The exact scaled centers and edge midpoints have pairwise distances at least \(4\), by the separation proved above. Since each rational center and midpoint moves by less than \(\varepsilon\), we have $|p-q|\ge4-2\varepsilon>2$ for any two distinct points \(p,q\) among the \(x_v\)'s and \(m_{uv}\)'s. This proves the first condition.

For every edge \(uv\), the approximation gives $8-2\varepsilon<|x_u-x_v|<8+2\varepsilon$, and hence \(2\le |x_u-x_v|\le10\). Moreover, for \(w\notin\{u,v\}\), we have
$
|x_w-m_{uv}|\ge4\sqrt3-2\varepsilon,
$
and 
$
\frac{|x_u-x_v|}{2}\le4+\varepsilon.
$
Consequently,
\[
\begin{aligned}
	|x_w-m_{uv}|^2-\frac{|x_u-x_v|^2}{4}
	&\ge (4\sqrt3-2\varepsilon)^2-(4+\varepsilon)^2>1,
\end{aligned}
\]
where the last inequality follows from \(\varepsilon\le1/100\). This proves the second condition.
	
	\medskip
	
	Finally, the grid embedding has polynomially bounded coordinates, and the local displacement patterns have bounded extent. Thus there is an integer $M$, polynomially bounded in $m'+e'$, such that $c_v\in[-M,M]^2$ for every $v\in V$. The points $x_v$ lie in $[-4M-1,4M+1]^2$. Translating them by $(4M+1,4M+1)$ places them in $[0,8M+2]^2$ without affecting distances or planarity. Choosing $b=\max\{8M+2,\ m+e+100\}$ ensures that  $b$ is an integer polynomially bounded in the original instance size, and the third condition holds.
	
	\medskip
	
	All constructions and rational approximations take polynomial time, and the output coordinates have polynomial encoding length. We have therefore reduced Vertex Cover on planar graphs of maximum degree at most three to Independent Set on penny graphs supplied with rational planar representations satisfying the three stated conditions. The reduction preserves the answer, since
	\[
	G'\text{ has a vertex cover of size at most }k'
	\Longleftrightarrow
	\alpha(G)\ge k.
	\]
	Consequently, the problem is NP-hard under the stated restrictions.
\end{proof}

\bdConstruction* \label{lem:bd-construction*}

\medskip
Recall the following definitions from Bukh and Dong~\cite{Bukh2025}.
 For any $x = (x_1, \dotsc, x_d) \in \mathbb{R}^d$, we write $\pi_1(x) = x_1$. 
 
\medskip
\begin{definition}

A finite set $P \subset \mathbb{R}^d$ as \emph{regular} if
\vspace{-0.1em}
\begin{enumerate}
	\item the projection of $P$ to any coordinate axis is injective, and

	\item the original set $P \subset \mathbb{R}^d$ is in general position and generic, and

	\item the projection set $\pi(P) \subset \mathbb{R}^{d-1}$ is in general position and generic. 
\end{enumerate}
\end{definition}

\begin{definition}
    
A sequence of points $(p_1, p_2, \dotsc)$ in $\mathbb{R}^d$ is called \emph{ordered} if $\pi_1(p_1) < \pi_1(p_2) < \dotsb$. Any regular point set $P \subset \mathbb{R}^d$ can be sorted to make an ordered sequence. We thus may assume that, $\pi_1(p_1) < \dotsb < \pi_1(p_m)$. We also write $P_{a, b} = \{p_t \in P : t \equiv a \pmod b\}$ for $b \ge 2$ and $a \in [b]$. For instance, $P_{1, 2} = \{p_1, p_3, \dotsc\}$ and $P_{2, 2} = \{p_2, p_4, \dotsc\}$. 

\medskip
We define \emph{$d$-oscillators} recursively. Let $P = \{p_1, \dotsc, p_m\} \subset \mathbb{R}^d$ be a finite point set. 
\vspace{-0.1em}
\begin{enumerate}
	\item \label{osci:dim1} If $m = 1$ or $d = 1$, then $P$ is a $d$-oscillator. 

	\item \label{osci:dim2} Suppose $m \ge 2$ and $d \ge 2$. If
\vspace{-0.1em}
	\begin{itemize}
		\item $P$ is regular, and
		\item both $P_{1, 2}$ and $P_{2, 2}$ are $d$-oscillators, and
		\item either $P_{1, 2}$ is high above $P_{2, 2}$ or $P_{2, 2}$ is high above $P_{1, 2}$, and
		\item $\pi(P) \subset \mathbb{R}^{d-1}$ is a $(d-1)$-oscillator, 
	\end{itemize}\vspace{-0.1em}
	then $P$ is a $d$-oscillator. 
\end{enumerate}
\end{definition}

\begin{proof}
	We use the construction in the proof of Theorem~20 of
	Bukh and Dong~\cite{Bukh2025}, specialized to dimension three.
	The proof is not intended to be self-contained: we use the geometric results of Bukh and Dong as a starting point, but spell out how their arguments can be made effective over the rationals and adapted to yield the polynomial-time and bit-complexity bounds required here.
    
	Throughout, polynomial time means polynomial in $R^3$.
	Set $\varepsilon_0=1/(100R^2)$.
	
	\medskip
	
	We first construct a rational three-dimensional oscillator
	$P=(p_0,\ldots,p_{R-1})$ satisfying
	$\|p_j-(j,0,0)\|<\varepsilon_0$.
	
	The dimension-extension argument in Lemma~13 of
	\cite{Bukh2025} can be made effective as follows. Use the
	binary digit heights
	$(j)_\xi=\sum_r a_r\xi^{r+1}$, where
	$j=\sum_r a_r2^r$. For every node in the binary
	even/odd recursion tree and every relevant pair of subsets,
	the high-above difference is a rational polynomial
	$D(\xi)=\xi+O(\xi^2)$. Its coefficients are computable
	from constant-size rational linear systems. There are
	polynomially many such polynomials, so one can compute
	a rational $\xi>0$ small enough that all these differences
	are positive. The allowed height perturbations can then
	be chosen recursively down the tree, using the identities
	$(2j)_\xi=\xi(j)_\xi$ and
	$(2j+1)_\xi=\xi+\xi(j)_\xi$. This gives rational
	parameters of polynomial bit length.
	
	To implement Lemma~14, use the polynomial bound on the
	number of bad heights from Appendix~A of \cite{Bukh2025}.
	Testing one more rational candidate than this bound
	guarantees a good height; regularity is checked by exact
	rational determinant tests. Thus both dimension-extension
	steps can be carried out deterministically in polynomial
	time. Applying them twice, with sufficiently small
	tolerances as in Proposition~15 of \cite{Bukh2025},
	gives the required rational oscillator \(P\), with all
	coordinate bit lengths polynomial in $\log R$.
	
	Since the oscillator conditions are finitely many strict
	polynomial inequalities in the coordinates, we can also
	compute a rational stability radius $\gamma>0$ such that
	every perturbation of $P$ by less than $\gamma$ remains
	an oscillator. Indeed, clear denominators in these
	inequalities, bound their gradients on a unit
	neighborhood, and take the minimum of the resulting
	positive rational margins. There are polynomially many
	conditions, each involving a bounded number of points,
	so $\gamma$ has polynomial bit length and is computable
	in polynomial time.
	
\medskip

	Let $T_\eta(x_1,x_2,x_3)=(x_1,\eta x_2,\eta x_3)$
	and $\sigma(x_1,x_2,x_3)=(x_3,x_1,x_2)$. Choose
	\[
	\eta_1=\frac{\varepsilon_0}{100},\qquad
	\eta_2=\frac{\eta_1\gamma}{10^6R^4},\qquad
	\eta_3=\frac{\eta_2\gamma}{10^6R^4},
	\]
	and set
	\[
	S_i=\sigma^{i-1}T_{\eta_i},\qquad
	Q'=S_1(P)+S_2(P)+S_3(P).
	\]
	The natural bijection between \(Q'\) and
	$\{0,\ldots,R-1\}^3$ moves every grid point by less
	than $\varepsilon_0/50$.
	
	We use the transformations and estimates in Lemma~21
	of \cite{Bukh2025}. For a lattice line segment whose first
	nonzero direction coordinate is $r$, that lemma gives,
	after the prescribed affine transformation, a perturbation
	of the corresponding subsequence of $T_{\eta_r}(P)$
	by at most $100R^4\sum_{j>r}\eta_j$.
	By the choice of scales, this is less than
	$\eta_r\gamma$. The stability of $P$, together with
	Proposition~11 of \cite{Bukh2025}, therefore implies that
	every such transformed line subset is a three-dimensional
	oscillator.
	
	Now choose a rational $\rho>0$ smaller than both
	$\varepsilon_0/4$ and $\eta_3\gamma/(100R)$.
	Perturb $Q'$ by less than $\rho$ to obtain a rational
	set $Q_R$ in general position. This can be done
	deterministically: keep four affinely independent points
	fixed and perturb the others one at a time along a rational
	cubic curve. Each plane through three previously chosen
	points excludes at most three candidates, so polynomially
	many rational candidates suffice. Exact determinant tests
	select the first admissible candidate. The perturbation
	bound and the operator-norm estimate in Lemma~21 ensure
	that all the transformed line subsets remain oscillators.
	In particular, $Q_R$ is in general position, is within
	$\varepsilon_0$ of the cubic grid, and has the line
	properties required by Theorem~20.
	
\medskip

	For completeness, we check the small-perturbation condition
	used in the counting argument of Theorem~20. Let
	$C\subseteq\{0,\ldots,R-1\}^3$ correspond to a convex
 subset of $Q_R$. Then
	\[
	\operatorname{int}(\operatorname{conv}C)\cap C=\varnothing.
	\]
	Indeed, if a grid point \(g\in C\) were interior to
	$\operatorname{conv}C$, every facet of
	$\operatorname{conv}(C\setminus\{g\})$ would have an
	integer normal vector of norm at most $3R^2$. Since
	$g$ is strictly inside, its distance from every facet
	hyperplane would be at least $1/(3R^2)$. Thus the ball
	of that radius about $g$ lies in
	$\operatorname{conv}(C\setminus\{g\})$. A perturbation
	of each point by less than $\varepsilon_0$ cannot move
	the corresponding point outside the convex hull of the
	others, a contradiction.
	
	All hypotheses of the Bukh--Dong counting argument are
	therefore satisfied, and Theorem~20 gives
	\[
	g(Q_R)\le C_0R^{3/2}
	\]
	for an absolute constant $C_0$. Taking an integer
	$C\ge\max\{1,C_0\}$ completes the proof.
	
	All choices above are rational and computable in polynomial
	time. The oscillator construction, stability radius, scale
	parameters, and final perturbation have polynomial bit
	length in $\log R$. Hence $Q_R$ is polynomially
	encodable.
\end{proof}

\end{document}